\documentclass[11pt,a4paper,reqno]{amsart}

\usepackage[left=2.7cm, right=2.7cm, top=2.6cm, bottom=2.6cm]{geometry}

\usepackage[T1]{fontenc}
\usepackage{lmodern}
\usepackage{amsmath,amssymb,amsthm,mathtools}
\usepackage{microtype}
\usepackage[unicode,breaklinks=true,bookmarksnumbered=true,
 bookmarksopen=true,bookmarksopenlevel=0,bookmarksdepth=3]{hyperref}
\allowdisplaybreaks[2]
\hypersetup{
  colorlinks=false,
  pdfborder={0 0 0.7},
  linkbordercolor={1 0 0},
  citebordercolor={0 1 0}
}

\theoremstyle{plain}
\newtheorem{theorem}{Theorem}[section]
\newtheorem*{conjecture}{Conjecture}
\newtheorem{lemma}[theorem]{Lemma}
\newtheorem{proposition}[theorem]{Proposition}
\newtheorem{corollary}[theorem]{Corollary}
\numberwithin{equation}{section}

\newcommand{\Z}{\mathbb Z}
\newcommand{\Q}{\mathbb Q}
\newcommand{\R}{\mathbb R}
\newcommand{\F}{\mathbb F_p}
\newcommand{\TT}{S^1}
\newcommand{\im}{\operatorname{im}}
\DeclareMathOperator{\crl}{cr}
\newcommand{\coker}{\operatorname{coker}}
\newcommand{\rk}{\operatorname{rank}}
\newcommand{\arx}[1]{\href{https://arxiv.org/abs/#1}{\mbox{arXiv:#1}}}
\newcommand{\Sset}{\mathcal S}
\newcommand{\ind}{\mathbf 1}
\newcommand{\fr}[1]{\{#1\}}
\newcommand{\cE}{\mathcal E}
\newcommand{\cR}{\mathcal R}
\newcommand{\cL}{\mathcal L}
\newcommand{\cN}{\mathcal N}

\hypersetup{pdftitle={Morse rigidity and multiplicity of closed geodesics on simply connected Finsler manifolds},
 pdfauthor={Huagui Duan, Zihao Qi, Yan Wu, Dong Xie},
 pdfsubject={Closed geodesics, free loop spaces and Smith inequalities},
 pdfkeywords={Closed geodesics; bumpy Finsler metrics; Morse rigidity; persistent homology; Smith inequality}}

\title[Morse rigidity and multiplicity of closed geodesics]{Morse rigidity and multiplicity of closed geodesics\\ on simply connected Finsler manifolds}

\author[H.~Duan]{Huagui Duan}
\address[Huagui Duan]{School of Mathematics, Jilin University,
  Changchun 130012, China}
\email{\href{mailto:duanhg@nankai.edu.cn}{\nolinkurl{duanhg@nankai.edu.cn}}}

\author[Z.~Qi]{Zihao Qi}
\address[Zihao Qi]{School of Mathematical Sciences, Nankai University,
  Tianjin 300071, China}
\email{\href{mailto:1120230029@mail.nankai.edu.cn}{\nolinkurl{1120230029@mail.nankai.edu.cn}}}

\author[Y.~Wu]{Yan Wu}
\address[Yan Wu]{School of Mathematical Sciences, Nankai University,
  Tianjin 300071, China}
\email{\href{mailto:1120260019@mail.nankai.edu.cn}{\nolinkurl{1120260019@mail.nankai.edu.cn}}}

\author[D.~Xie]{Dong Xie}
\address[Dong Xie]{School of Mathematical Sciences, Nankai University,
  Tianjin 300071, China and\newline
  Centre de recherches math\'ematiques,
  Universit\'e de Montr\'eal, Montr\'eal, QC~H3C~3J7,~Canada}
\email{\href{mailto:dong.xie@nankai.edu.cn}{\nolinkurl{dong.xie@nankai.edu.cn}}}

\subjclass[2020]{Primary 53C22, 58E10; Secondary 53C60, 55N31}
\keywords{Closed geodesics; bumpy Finsler metrics; Morse rigidity;
  persistent homology; Smith~inequality}
\date{}

\AtBeginDocument{{\fontencoding{OT1}\footnotesize\selectfont}}

\begin{document}

\begin{abstract}
Let $F$ be a bumpy Finsler metric on a closed simply connected
manifold $M$ of dimension $n\ge3$. We prove that $(M,F)$ carries
at least four distinct prime closed geodesics. In particular,
the Katok-Anosov conjecture holds for bumpy metrics on $S^3$ and $S^4$.
If $n$ is odd and every prime closed geodesic has positive
Morse index, we obtain at least $\min\{n+1,(n+9)/2\}$ distinct
prime closed geodesics. These bounds  were derived from a Morse rigidity theorem for
the free loop space $\Lambda M$. If there are only finitely
many distinct prime closed geodesics, the rational
$\TT$-equivariant Morse-type numbers differ from the
corresponding Betti numbers of $(\Lambda M/\TT,M)$ by
the same constant in all degrees $j\ge n$.
The proof uses a Smith inequality for finite bars in the
persistent homology of $(\Lambda M,M)$ over $\F$ for
large primes $p$.
\end{abstract}
\maketitle

\pdfbookmark[1]{Contents}{contents}
\begingroup
\hypersetup{linktoc=none,hidelinks}
\let\plaincontentsline\contentsline
\renewcommand{\contentsline}[4]{%
  \def\tocdestination{#4}%
  \plaincontentsline{#1}{#2}{#3}{#4}}
\let\plaintocsection\tocsection
\renewcommand{\tocsection}[3]{%
  \plaintocsection{#1}{#2}{\hyperlink{\tocdestination}{#3}}}
\let\tocsubsection\tocsection
\makeatletter
\def\l@section{\@tocline{1}{2pt plus .5pt}{0pt}{}{\bfseries}}
\def\l@subsection{\@tocline{2}{0pt}{2.15em}{3.4em}{}}
\makeatother
\tableofcontents
\endgroup

\section{Introduction and main results}\label{intro}

\subsection{Background}\label{intro:background}

Let $F$ be a smooth Finsler metric on a closed simply connected
manifold $M$ of dimension $n\ge2$. Recall that a closed geodesic
on $(M,F)$ is a closed curve that locally minimizes length.
As usual, a closed geodesic $c\colon\R/\Z\to M$ is called
\emph{prime} if it is not a multiple covering of another closed
geodesic. Here the $m$th iterate $c^m$ of $c$ is defined by
$c^m(t)=c(mt)$ for every $m\ge1$.

We call $F$ \emph{reversible} if $F(v)=F(-v)$ for all $v\in TM$
and \emph{irreversible} otherwise.
For a closed geodesic $c$, let $c^{-1}$ denote its reverse,
given by $c^{-1}(t)=c(1-t)$.
If $F$ is reversible, then $c^{-1}$ is again a closed geodesic.
If $F$ is irreversible, $c^{-1}$ need not be a geodesic.

Two prime closed geodesics $c$ and $\gamma$ are called
\emph{distinct} if there is no $\theta\in\R/\Z$ such that
$c(t)=\gamma(t+\theta)$ for all $t$. Two closed geodesics
are called \emph{geometrically distinct} if their images differ.
We denote by $\cN(M,F)$ the number of distinct prime closed
geodesics on $(M,F)$. In particular, we count $c$ and
$c^{-1}$ separately whenever $c^{-1}$ is also a geodesic.

Lyusternik and Fet \cite{LF} proved that every Riemannian
metric on $M$ admits at least one closed geodesic.
The same variational argument applies to Finsler metrics
and yields $\cN(M,F)\ge1$ (see, e.g., \cite{BL}).
Gromoll and Meyer \cite[Theorem~4]{GM} proved that if the
rational Betti numbers of the free loop space of $M$ are
unbounded, then $\cN(M,F)=\infty$ for every Riemannian
metric $F$ on $M$.
Matthias \cite{Mat} extended this result to Finsler metrics
(see also \cite[Corollary~1.17]{Lu}).
By a theorem of Vigu\'e-Poirrier and Sullivan \cite{VPS},
these Betti numbers are unbounded if and only if
$H^*(M;\Q)$ requires at least two algebra generators.

It follows that if $\cN(M,F)<\infty$, then the rational
cohomology ring of $M$ has the form
\begin{equation}\label{intro:params}
 H^*(M;\Q)\cong\Q[x]/(x^{h+1}),\qquad
 d\coloneqq\deg x\ge2,\quad h\ge1,\quad n=dh.
\end{equation}
If $d$ is odd, graded commutativity implies that $h=1$.
The simply connected compact rank-one symmetric spaces (CROSSes),
namely $S^n$, $\mathbb CP^h$, $\mathbb HP^h$ and $\mathbb OP^2$,
all satisfy \eqref{intro:params}.
Recently, Duan and Xie \cite{DXgrowth} showed that if
$\cN(M,F)<\infty$, then $M$ has the same integral cohomology
ring as one of these spaces.

By the work of Franks \cite{Franks} and Bangert \cite{Bangert},
every Riemannian metric on $S^2$ admits infinitely many
geometrically distinct closed geodesics.
\cite{OpenAI} proved the same result for
$S^n$ with $n\ge3$, and Chen, Deng and Zhang \cite{CDZcross}
extended it to all simply connected CROSSes.
More generally, Chen, Deng and Zhang \cite[Theorem~A]{CDZ}
and Y. Wang \cite[Corollary~B]{W} independently proved that
every closed connected Riemannian manifold of dimension at least
two with finite fundamental group admits infinitely many
geometrically distinct closed geodesics.

For reversible Finsler metrics, the corresponding result on
$S^2$ is due to De Philippis, Marini, Mazzucchelli and Suhr
\cite[Theorem~1.5]{DPMMS}.
Kitamura \cite{Kit} has proposed a proof for $S^n$ with $n\ge3$.
More recently, Goel \cite{Goel} has announced
an extension to all closed connected manifolds of dimension
at least two with finite fundamental group.

In contrast, every simply connected CROSS admits an irreversible
Finsler metric with only finitely many distinct prime closed
geodesics. For the Katok--Ziller metrics \cite{Katok,Ziller},
the number of such geodesics is given by
\[
 \cN(M,F)=
 \begin{cases}
  n+1,&n\text{ odd},\\
  n(h+1)/2,&n\text{ even},
 \end{cases}
\]
where $n$ and $h$ are as in \eqref{intro:params}.
For any $M$ satisfying \eqref{intro:params}, we denote the
right-hand side by $K(M)$.
In particular, $K(S^n)=2\lfloor(n+1)/2\rfloor$.
The Katok-Anosov conjecture \cite{Anosov} asserts that
$\cN(S^n,F)\ge K(S^n)$ for every Finsler metric $F$ on $S^n$.

The following dichotomy, conjectured by Duan, Long and Wang
\cite[Remark~1.9 (ii)]{DLW}, strengthens the Katok-Anosov conjecture
on spheres.

\begin{conjecture}
Let $M$ be a closed simply connected manifold satisfying
\eqref{intro:params}. For every Finsler metric $F$ on $M$,
\[
 \cN(M,F)=K(M)\qquad\text{or}\qquad \cN(M,F)=\infty.
\]
\end{conjecture}

On $S^2$, Bangert and Long \cite{BL} proved
the Anosov conjecture, and Cristofaro-Gardiner, Hryniewicz,
Hutchings and Liu \cite[Corollary~1.4]{CHHL} subsequently
established the dichotomy.

From now on, we assume that $n\ge3$.
Recall that a closed geodesic is \emph{nondegenerate} if $1$
is not an eigenvalue of its linearized Poincar\'e map.
It is \emph{elliptic} if all eigenvalues of this map lie on
the unit circle. A Finsler metric is called \emph{bumpy}
if all its closed geodesics, including their iterates, are
nondegenerate.

For bumpy irreversible Finsler metrics on $M$, Duan, Long
and Wang \cite[Corollary~1.2]{DLWtwo} proved that
$\cN(M,F)\ge2$ (see also \cite[Corollary~1.14 (i)]{AGKM}).
Duan and Xie \cite{DXell} subsequently proved
the dichotomy under the additional assumptions that $M$
satisfies \eqref{intro:params} and that every prime closed
geodesic is elliptic.

Under a pinching condition on the flag curvature,
Wei Wang \cite{WangAnosov} proved the
Anosov conjecture for bumpy Finsler spheres. For related results
on pinched Finsler spheres without the bumpiness assumption, see
\cite{WangPinched,DX,DoD}.

Let $i(c)$ denote the Morse index of a closed geodesic $c$.
For bumpy irreversible metrics on even-dimensional manifolds
$M$ satisfying \eqref{intro:params}, Duan, Long and Wang
\cite[Theorem~1.1]{DLW} proved that $\cN(M,F)\ge K(M)$
if $i(c)>0$ for every prime closed geodesic $c$.

For bumpy metrics on odd-dimensional spheres, Duan, Long
and Wang \cite[Theorem~1.5]{DLW} proved that
$\cN(S^n,F)\ge K(S^n)=n+1$ if $i(c)\ge2$ for every prime
closed geodesic $c$.
Under the weaker assumption that $i(c)>0$ for every prime
closed geodesic $c$, Duan and Qi \cite{DQ}
obtained $\cN(S^3,F)\ge4$, and Duan and Xie \cite{DXodd}
obtained $\cN(S^n,F)\ge(n+5)/2$ for odd $n\ge5$.

\subsection{Main results}\label{intro:results}

We first establish the following lower bounds for $\cN(M,F)$.

\begin{theorem}\label{four:main}
Let $F$ be a bumpy Finsler metric on a closed simply connected
manifold $M$ of dimension $n\ge3$.
Then $\cN(M,F)\ge4$. Moreover, if $n$ is odd and $i(c)>0$
for every prime closed geodesic $c$, then
\begin{equation}\label{odd:bound}
 \cN(M,F)\ge\min\left\{n+1,\frac{n+9}{2}\right\}.
\end{equation}
\end{theorem}

Theorem~\ref{four:main} proves the
Katok-Anosov conjecture for bumpy metrics on $S^3$ and $S^4$.
By \eqref{odd:bound}, the conjecture also holds for bumpy
metrics on $S^5$ and $S^7$ provided that $i(c)>0$ for every
prime closed geodesic $c$.

The proof of Theorem~\ref{four:main} rests on a rigidity property
of the rational equivariant Morse-type numbers of the energy functional.
Let $\Lambda M$ be the space of $W^{1,2}$ loops in $M$.
The circle $\TT=\R/\Z$ acts on $\Lambda M$ by time translation.
We identify $M$ with the subspace of constant loops.
The rational Betti numbers of the orbit space relative to
the constant loops are
\[
 b_j\coloneqq\dim_\Q H_j(\Lambda M/\TT,M;\Q).
\]

Choose a representative $c$ from each $\TT$-orbit of prime
closed geodesics. For $m\ge1$, we call the iterate $c^m$
\emph{good} if $i(c^m)-i(c)$ is even and \emph{bad} otherwise.
For a bumpy metric $F$, the rational equivariant Morse-type numbers
are given by
\begin{equation}\label{eq:mb}
 M_j\coloneqq\#\{(c,m):m\ge1,\ c^m\text{ is good},\ i(c^m)=j\}.
\end{equation}

The Morse inequalities give $M_j\ge b_j$ for all $j\ge0$.
Our next theorem shows that if $\cN(M,F)<\infty$, then
$M_j-b_j$ is independent of $j$ for $j\ge n$. We called it the \emph{Morse rigidity} theorem, which will be of separate interest.

\begin{theorem}\label{main:rig}
Let $F$ be a bumpy Finsler metric on a closed simply connected
manifold $M$ of dimension $n\ge3$. If $\cN(M,F)<\infty$, then
\begin{equation}\label{tail}
 M_j=b_j+M_n\qquad(j\ge n).
\end{equation}
\end{theorem}

In Section~\ref{sec:basicbounds}, we show that for a bumpy
metric $F$ on a manifold $M$ satisfying \eqref{intro:params},
$\cN(M,F)<K(M)$ implies $M_n\ge3$.
Combining this estimate with \eqref{tail}, we obtain the
following corollary.

\begin{corollary}\label{cor:one-degree}
Let $F$ be a bumpy Finsler metric on a closed simply connected
manifold $M$ of dimension $n\ge3$ satisfying \eqref{intro:params}.
If $M_j\le b_j+2$ for some $j\ge n$, then $\cN(M,F)\ge K(M)$.
\end{corollary}

The questions of multiplicity and Morse rigidity also arise for
closed characteristics on nondegenerate compact star-shaped
hypersurfaces in $\R^{2n}$. These questions will be addressed
in a forthcoming paper by Dong, Duan, Qi and Xie \cite{DDQX}.

\subsection{Outline of the proofs}\label{intro:outline}

Theorem~\ref{four:main} and Corollary~\ref{cor:one-degree}
are immediate if $\cN(M,F)=\infty$. We may therefore
assume that $\cN(M,F)<\infty$, in which case
\eqref{intro:params} holds. Steps~1--3 outline the proof of
Theorem~\ref{main:rig}, and Step~4 explains how we use it to
prove Theorem~\ref{four:main} and Corollary~\ref{cor:one-degree}.

\smallskip

\emph{Step~1. Morse-type numbers and finite bars.}

\smallskip

We filter $\Lambda M$ by the open sublevels $\Lambda_{\cR}^{<a}M$
of $\cR=\sqrt{2\cE}$, where $\cE$ is the energy functional.
For a sufficiently large odd prime $p$, let $T_j$ denote the number
of finite bars of degree $j$ in the barcode of
$H_*(\Lambda_{\cR}^{<a}M,M;\F)$ (see Section~\ref{sec:barcode-counts}).
A good iterate of index $j$ contributes
one generator to local $\TT$-equivariant cohomology over $\Q$
in degree $j$ and one to ordinary local homology over $\F$ in
each of degrees $j$ and $j+1$.
The Betti numbers of $(\Lambda M,M)$ over $\F$ and $\Q$
agree by \eqref{lift:ordinary}.
By counting bar endpoints and
comparing the rational Betti numbers of $(\Lambda M,M)$ and
$(\Lambda M/\TT,M)$, we prove in
Proposition~\ref{prop:finite-bars} that
\[
 T_j=M_j-b_j\qquad(j\equiv n-1\pmod 2).
\]

\smallskip
\emph{Step~2. Right endpoints of finite bars.}

\smallskip

We compute $T_j$ by counting the finite bars of degree $j$
ending at each critical length.
For a positive regular value $a$ of $\cR$, let $T_{\overline{n-1}}(a)$
count the finite bars that contain $a$ and have degree
congruent to $n-1$ modulo two.
By Proposition~\ref{x:l:depth}, every finite bar has length at
most $C_{\F}$. Hence every bar counted by $T_{\overline{n-1}}(a)$
begins in $[a-C_{\F},a)$. Since $\cN(M,F)<\infty$, the number of good iterates with lengths
in this interval is bounded independently of $a$.
By \eqref{eq:local-endpoints}, the same bound holds for
$T_{\overline{n-1}}(a)$.

In Section~\ref{sec:smith} we use $p$-fold iteration to prove
the Smith inequality
\[
 T_{\overline{n-1}}(a)\ge
 T_{\overline{n-1}}(a/p)+\nu_{\overline{n-1}}(a).
\]
Here $\nu_{\overline{n-1}}(a)$ is the codimension of the image
of the forgetful map from $\TT$-equivariant to ordinary cohomology
of $(\Lambda_{\cR}^{<a}M,M)$ over $\F$, summed over
$j\equiv n-1\pmod 2$.
If $T_{\overline{n-1}}(a)=T_{\overline{n-1}}(a/p)$,
then $\nu_{\overline{n-1}}(a)=0$ and the forgetful map is
surjective in each of these degrees.

Now fix a critical length $a$ and suppose that
$\nu_{\overline{n-1}}$ vanishes at regular values just below and above $a$.
Assume also that $p\nmid m$ for every iterate $c^m$ of length $a$.
Using the local Batalin--Vilkovisky (BV) operator,
we show in Proposition~\ref{local} that for
$j\equiv n-1\pmod 2$ the number of finite bars of degree $j$
ending at $a$ equals the number of good iterates of length $a$
and index $j+1$.

\smallskip
\emph{Step~3. Morse rigidity.}

\smallskip

Fix $q\ge n+1$ with $q\equiv n-1\pmod 2$ and choose $p$
sufficiently large in terms of $q$. To prove
$M_{q-1}=M_q-b_q=M_{q+1}$, we count the right endpoints of
finite bars of degrees $2N-q$ and $2N+q$ for a suitable $N$.

Every prime closed geodesic $c$ has positive mean index
$\widehat i(c)$ by \eqref{eq:positive}. We group these geodesics
by the ratio $s=\cL(c)/\widehat i(c)$.
By \eqref{eq:strictindex}, an iterate of $c$ contributing an
endpoint of a bar of degree $j$ has length $sj+O(1)$. For large $j$ the
lengths corresponding to distinct ratios differ by more than $C_{\F}$.
Thus both endpoints of a finite bar of degree $j$ correspond to
the same ratio.

Following the proof of \cite[Proposition~5.4]{W},
we maximize $\sum_s T_{\overline{n-1}}(sx)$
over $x>0$ with all $sx$ regular, where $s$ runs over the distinct
ratios. The sum is bounded, integer-valued and locally constant,
so it attains its maximum on some open interval $I$.
For $x\in I$ with all $psx$ regular, the Smith inequality
ensures that no summand decreases under $x\mapsto px$.
Since the sum is maximal, each summand remains unchanged.
Iteration and local constancy at regular values then give
$T_{\overline{n-1}}(a)=T_{\overline{n-1}}(a/p)$ for every
regular value $a\in sp^k I$, every $s$ and every $k\ge1$
(Lemma~\ref{lem:smith-interval}).

By the enhanced common index jump theorem
(Lemma~\ref{main:returns}), we can choose $2N$ divisible by
the period $D$ in \eqref{loop:betti}. For each $j\in\{2N-q,2N+q\}$,
consider the lengths $a$ of good iterates of index $j$ or $j+1$.
By \eqref{eq:local-endpoints}, these lengths include all right
endpoints of finite bars of degree $j$.
For iterates with ratio $s$, we have $a=2Ns+O(1)$.
Since the possible values of $N$ have bounded gaps, for large
$k$ we can arrange that $a\in sp^k I$ for every such iterate
and both choices of $j$.

For each such $a$, our choice of $p$ and the divisibility
conditions in Lemma~\ref{main:returns} ensure that $p\nmid m$
for every iterate $c^m$ of length $a$. By Lemma~\ref{lem:smith-interval}
and the Smith inequality, $\nu_{\overline{n-1}}$ vanishes at
regular values just below and above $a$. For each $j$, summing
\eqref{bd} over the distinct lengths $a$ gives $T_j=M_{j+1}$.
By the index jump relations, $M_{2N\pm q+1}=M_{q\pm1}$ and
$M_{2N\pm q}=M_q$, while
\eqref{eq:both-betti} gives $b_{2N\pm q}=b_q$.
By \eqref{main:finite} we obtain
\[
 M_{q-1}=T_{2N-q}=M_q-b_q=T_{2N+q}=M_{q+1}.
\]
Taking $q=n+1,n+3,\ldots$ gives \eqref{tail} since
$b_{n+2k}=0$ for $k\ge0$.

\smallskip
\emph{Step~4. Lower bounds for $\cN(M,F)$.}

\smallskip

We may assume that $\cN(M,F)<K(M)$, since $K(M)\ge4$ and
$K(M)=n+1$ for odd $n$.
In Section~\ref{sec:counting} we use
Lemma~\ref{main:returns} and Theorem~\ref{main:rig} to compute the
alternating sum of the Morse-type numbers over $[2N-(n-1),2N+(n-1)]$
in two ways. By the resulting counting identity \eqref{x:eq:N}
and the strong Morse inequality
\eqref{morse}, $M_n$ exceeds the number of distinct prime closed
geodesics whose indices have the same parity as $n$.
Since $M_n>0$, there is at least one such geodesic. Hence
$M_n\ge2$, and \eqref{tail} gives $M_j\ge2$ for all $j\ge n$.

If only one prime closed geodesic had index of a given parity,
the numbers of its good iterates in successive degrees would
form an eventually periodic sequence by \eqref{tail} and
\eqref{loop:betti}. Lemma~\ref{four:single} would then give
$M_j\le1$ in every degree of that parity, a contradiction.
Thus there are at least two distinct prime closed geodesics
of each index parity. Applying \eqref{x:eq:N} again gives
$M_n\ge3$, which together with \eqref{tail} proves
Corollary~\ref{cor:one-degree}.

Finally, suppose that $n$ is odd and every prime closed geodesic
has positive Morse index. Then $M_0=0$.
In Section~\ref{sec:central} we count the good iterates of
index $2N$ to obtain \eqref{weak}. Since $K(M)=n+1$, this gives
\[
 2\cN(M,F)\ge n+7+2R_n,
\]
where $R_n$ is the Morse remainder defined in \eqref{morse}.
Counting the good iterates of index $2N+1$ gives $M_1>0$.

It remains to show that $R_n\ge1$.
In Section~\ref{sec:ratios} we use the estimate on the left
endpoints of infinite bars in Proposition~\ref{x:l:depth} to
show that, for each ratio $s$, the number of finite bars
of degree $j$ equals the number of good iterates of index
$j+1$ for all sufficiently large $j\equiv n-1\pmod 2$
(Lemma~\ref{sp:slope}). We use this equality to prove
Lemma~\ref{max:first}, which together with Lemma~\ref{sp:rec} gives
$0\le\nu_{\overline{n-1}}(a)\le R_n$ for every sufficiently
large odd prime $p$ and every positive regular value $a$ of $\cR$.
Choose a good iterate of index one and take $p$ larger than
the multiplicities of all iterates of the same length.
If $R_n=0$, Proposition~\ref{local} then forces a finite bar
of degree zero to end at this length.
This contradicts $T_0=M_0-b_0=0$ by \eqref{main:finite}.
Thus $R_n\ge1$ (Corollary~\ref{cor:strict}), and
$2\cN(M,F)\ge n+9$, proving \eqref{odd:bound}.

\section{Preliminaries}\label{sec:intro}

\subsection{Variational setting and index iteration}\label{sec:indices}\label{sec:loopcomparison}

Let $PM\coloneqq W^{1,2}([0,1],M)$ be the path space of $M$.
For $o\in M$, let
\[
 P_oM\coloneqq\{\eta\in PM\mid\eta(1)=o\}
\]
denote the subspace of paths ending at $o$.
The energy and length functionals of $F$ on $PM$ are given by
\[
 \cE(\eta)\mathrel{\coloneqq}\frac12\int_0^1 F(\eta(t),\dot\eta(t))^2\,dt,\qquad
       \cL(\eta)\mathrel{\coloneqq}\int_0^1 F(\eta(t),\dot\eta(t))\,dt.
\]

We identify the free loop space
$\Lambda M=W^{1,2}(\TT,M)$ with the subspace of $PM$
consisting of paths $\eta$ satisfying $\eta(0)=\eta(1)$.
The circle $\TT$ acts on $\Lambda M$ by time translation,
$\rho(\theta,\eta)(t)\coloneqq\eta(t+\theta)$.
Both functionals are invariant under this action.
We parametrize all closed geodesics with constant speed.
The nonconstant critical points of $\cE|_{\Lambda M}$
are precisely the closed geodesics.

We filter $\Lambda M$ by the square root energy functional
$\cR(\eta)\mathrel{\coloneqq}\sqrt{2\cE(\eta)}$. For $b\in\R$, put
\[
 \Lambda_{\cR}^{<b}M\coloneqq\{\eta\in\Lambda M\mid\cR(\eta)<b\},
 \qquad
 \Lambda_{\cL}^{<b}M\coloneqq\{\eta\in\Lambda M\mid\cL(\eta)<b\}.
\]
By the Cauchy--Schwarz inequality, $\cL(\eta)\le\cR(\eta)$
for every $\eta\in\Lambda M$, with equality if and only if the
$F$-speed of $\eta$ is constant almost everywhere.
In particular, $\cR(c)=\cL(c)$ for every closed geodesic $c$.
We call the positive critical values of $\cR$ \emph{critical lengths}.

\begin{lemma}\label{lem:length-comparison}
For every $b>0$, the inclusion
\[
 (\Lambda_{\cR}^{<b}M,M)\hookrightarrow(\Lambda_{\cL}^{<b}M,M)
\]
is a homotopy equivalence of pairs.
\end{lemma}

\begin{proof}
For Riemannian metrics, the assertion follows from
\cite[Lemma~3.9]{W}. We adapt the reparametrization argument
of \cite[(7.1)]{CDZ} to Finsler metrics, including
irreversible ones.

For $\eta\in\Lambda_{\cL}^{<b}M$ and $0\le s\le1$, set
\[
 \theta_s(t)\coloneqq t+\frac{s}{b}
 \left(\int_0^t F(\eta(u),\dot\eta(u))\,du-t\cL(\eta)\right).
\]
Then $\theta_s$ fixes both endpoints and
$\dot\theta_s\ge 1-\cL(\eta)/b>0$ almost everywhere.
Thus $\theta_s$ is an increasing homeomorphism of $[0,1]$
with Lipschitz inverse. The homotopy
$(\eta,s)\mapsto\eta\circ\theta_s^{-1}$ starts at the identity
and preserves $\cL$.
Since $\dot\theta_s=(1-s)+s\dot\theta_1$ and
$\dot\theta_1(t)\ge F(\eta(t),\dot\eta(t))/b$ almost everywhere,
a change of variables and the convexity of $x\mapsto 1/x$ on
$(0,\infty)$ give
\[
 \cR(\eta\circ\theta_s^{-1})^2
   =\int_0^1 \frac{F(\eta(t),\dot\eta(t))^2}{\dot\theta_s(t)}\,dt
   \le (1-s)\cR(\eta)^2+sb\cL(\eta).
\]
Since $b\cL(\eta)<b^2$, the homotopy takes $\Lambda_{\cL}^{<b}M$
into $\Lambda_{\cR}^{<b}M$ at $s=1$. It preserves $\Lambda_{\cR}^{<b}M$
for all $s$ and fixes the constant loops.

To verify continuity in $W^{1,2}$, fix a smooth embedding of
$M$ into Euclidean space.
Since $\dot\theta_s$ depends continuously on $(\eta,s)$ in
$L^2$ and is locally bounded away from zero,
$\theta_s^{-1}$ and $\eta\circ\theta_s^{-1}$ depend continuously
on $(\eta,s)$ in the uniform topology.
With respect to the Euclidean norm, we have
\[
 \bigl\|(\eta\circ\theta_s^{-1})'\bigr\|_{L^2}^2
 =\int_0^1\frac{|\dot\eta(t)|^2}{\dot\theta_s(t)}\,dt.
\]
Along any convergent sequence in $\Lambda_{\cL}^{<b}M\times[0,1]$,
$|\dot\eta|^2$ converges in $L^1$, while $1/\dot\theta_s$
converges in measure and remains uniformly bounded.
Thus the integral depends continuously on $(\eta,s)$.
Uniform convergence of the loops and boundedness of the derivatives
in $L^2$ give weak convergence of the derivatives. Convergence of
their norms then gives strong convergence.
\end{proof}

We recall the finite-dimensional approximation by broken geodesics.
Let $b>0$ and choose $k\ge1$ such that $b/\sqrt{k}$ is less than
the injectivity radius of $F$. The deformation in \cite[(3.8)]{BL}
retracts $\Lambda_{\cR}^{<b}M$
onto the space of broken geodesics
\[
 \Lambda(k,b)\mathrel{\coloneqq}\{\gamma\in\Lambda_{\cR}^{<b}M\ |
 \gamma|_{[i/k,(i+1)/k]}\text{ is a minimizing geodesic for }i=0,\ldots,k-1
 \}.
\]
The deformation fixes the constant loops, does not increase
$\cE$ and is $\Z_k$-equivariant.
In particular, it restricts to a deformation retraction of
$\Lambda_{\cR}^{<a}M$ onto $\Lambda(k,a)$ for every $0<a<b$.
Let $d_F$ denote the forward distance induced by $F$.
Recording the vertices identifies $\Lambda(k,b)$ with the open set
\[
 \left\{(x_0,\ldots,x_{k-1})\in M^k\,\middle|\,
 k\sum_{i=0}^{k-1}d_F(x_i,x_{i+1})^2<b^2\right\},
 \qquad x_k\coloneqq x_0.
\]
Suppose that $b$ is a regular value of $\cR$. Choose $b'>b$
so that $b'/\sqrt{k}$ is still less than the injectivity radius
of $F$. Every nonconstant critical point of $\cE|_{\Lambda(k,b')}$
is a closed geodesic (see \cite{BL}). Thus $b$ is also
a regular value of $\cR|_{\Lambda(k,b')}$, and $\Lambda(k,b)$
is the interior of a compact manifold with boundary. Hence
$H_q(\Lambda_{\cR}^{<b}M,M;\Z)$ is finitely generated and vanishes
for all sufficiently large $q$.

We next recall how the Morse index behaves under iteration.
For $\eta\in\Lambda M$ we write $\eta^m(t)=\eta(mt)$ for
its $m$th iterate, $m\ge1$. Then $\cL(\eta^m)=m\cL(\eta)$.
Since $\cE(\eta^m)=m^2\cE(\eta)$,
the differential of the iteration map at a closed geodesic $c$ pulls back the
second variation of $\cE$ at $c^m$ to $m^2$ times the second
variation at $c$.
Hence $i(c^m)\ge i(c)$.
The mean index is $\widehat i(c)\mathrel{\coloneqq}\lim_{m\to\infty}\frac{i(c^m)}m$.

Let $F$ be bumpy and let $c$ be a prime closed geodesic.
Let $r_c$ be the number (see \cite[Theorem~1.8.10]{Long}) of $2\times2$ rotation blocks in the normal form
of the linearized Poincar\'e map of $c$, counted with multiplicity,
and write $2\pi\theta_\ell$, $1\le\ell\le r_c$, for their rotation
angles, with $0<\theta_\ell<1$. Since $M$ is orientable, Long's
index iteration formula \cite[Theorem~8.3.1]{Long}, applied
as in \cite[(4.1)--(4.5)]{DuL07}, gives
\begin{equation}\label{eq:index-iteration}
 i(c^m)=m\bigl(i(c)-r_c\bigr)+r_c+
       2\sum_{\ell=1}^{r_c}\lfloor m\theta_\ell\rfloor.
\end{equation}
Reducing \eqref{eq:index-iteration} modulo two gives
$i(c^m)-i(c)\equiv(m-1)(i(c)-r_c)\pmod 2$. Thus every
odd iterate is good, and the even iterates are either all good
or all bad. Using the definition of $\widehat i(c)$, we rewrite
\eqref{eq:index-iteration} as
\begin{equation}\label{four:iter}
 i(c^m)=m\widehat i(c)+
 \sum_{\ell=1}^{r_c}\bigl(1-2\fr{m\theta_\ell}\bigr),
 \qquad m\ge1,
\end{equation}
where $\fr{x}\mathrel{\coloneqq}x-\lfloor x\rfloor$.
Since all iterates of $c$ are nondegenerate, each $\theta_\ell$
is irrational. Thus $0<\fr{m\theta_\ell}<1$ for every $m\ge1$
and every $\ell$. Since $r_c\le n-1$, \eqref{four:iter} gives
\begin{equation}\label{eq:strictindex}
 |i(c^m)-m\widehat i(c)|<n-1.
\end{equation}

Suppose in addition that $\cN(M,F)<\infty$. Since $M$ is simply
connected, no closed geodesic minimizes $\cE$
in its free homotopy class. Hence \cite[Lemma~3.2]{DuL08} gives
\begin{equation}\label{eq:positive}
 \widehat i(c)>0
\end{equation}
for every prime closed geodesic $c$, even when $i(c)=0$.
By \eqref{eq:strictindex} and \eqref{eq:positive},
$i(c^m)\to\infty$ as $m\to\infty$.
Thus only finitely many iterates have any given Morse index.

\subsection{Equivariant cohomology and the BV operator}\label{sec:local-homology}

Let $EG\to BG$ be a universal principal $G$-bundle, with
$G$ acting on $EG$ from the right. For a $G$-space $X$, put
$X_G\coloneqq EG\times_G X$. The Borel equivariant cohomology
of a $G$-pair $(X,A)$ with coefficients in a commutative ring $R$
is defined by
\[
 H_G^q(X,A;R)\coloneqq H^q(X_G,A_G;R).
\]

Let $(X,A)$ be an $\TT$-pair and denote the action by $\rho$.
The BV operator $\Delta$ raises the homological degree by one
and lowers the cohomological degree by one. For
$z\in H_{q-1}(X,A;R)$ and $x\in H^q(X,A;R)$, put
\[
 \Delta z\coloneqq\rho_*([\TT]\times z),\qquad
 \Delta x\coloneqq\rho^*x/[\TT],
\]
where the slant product is taken in the first factor. Thus
$\langle\Delta x,z\rangle=\langle x,\Delta z\rangle$.
Both operators are natural under equivariant maps of pairs.

Consider the circle bundle
\[
 \pi\colon (E\TT\times X,E\TT\times A)
 \longrightarrow (X_{\TT},A_{\TT}).
\]
Let $u\in H^2(B\TT;R)$ be the universal Euler class. We use the
same notation for its pullbacks. Since $E\TT$ is contractible,
the Gysin sequence of $\pi$ takes the form 
\[
 H^{q-2}_{\TT}(X,A;R)
 \xrightarrow{u} H^q_{\TT}(X,A;R)
 \xrightarrow{\pi^*} H^q(X,A;R)
 \xrightarrow{\pi_!} H^{q-1}_{\TT}(X,A;R)
 \xrightarrow{u} H^{q+1}_{\TT}(X,A;R).
\]
Here $u$ acts by cup product, $\pi^*$ is the forgetful map,
and $\pi_!$ is integration along the fiber.
We pull $\pi$ back along
itself. The pullback is the trivial circle bundle over
$E\TT\times X$. Under the identification of its total space
with $\TT\times E\TT\times X$, the two projections to
$E\TT\times X$ are
\[
 (s,e,x)\longmapsto(e,x),\qquad
 (s,e,x)\longmapsto(e\cdot s,\rho(-s,x)).
\]
Naturality of integration along the fiber and the definition
of $\Delta$ give
\begin{equation}\label{eq:bv-gysin}
 \pi^*\pi_!=\pm\Delta\colon H^q(X,A;R)\longrightarrow
 H^{q-1}(X,A;R).
\end{equation}

We now compute the local homology of a critical circle and the
action of the BV operator on its local cohomology. For the rest
of this subsection, assume that $F$ is bumpy.

Let $c$ be a prime closed geodesic and $m\ge1$. The iterate
$c^m$ has stabilizer $\Z_m$. Set $a=\cL(c^m)$.
We denote the homology, cohomology and Borel equivariant
cohomology of the pair
\[
 (\Lambda_{\cR}^{<a}M\cup\TT\cdot c^m,\Lambda_{\cR}^{<a}M)
\]
by $H_*^{\rm loc}(\TT\cdot c^m)$, $H^*_{\rm loc}(\TT\cdot c^m)$
and $H^*_{\TT,{\rm loc}}(\TT\cdot c^m)$, respectively.

By \cite[Proposition~3.12]{BL}, the degree-$q$ rational homology of
the quotient of this local pair by $\TT$ is
one-dimensional if $c^m$ is good and $q=i(c^m)$, and vanishes
otherwise. This gives the contribution of $c^m$ to \eqref{eq:mb}.

\begin{lemma}\label{lem:local-circle}
Let $\mathbb K$ be a field of characteristic different from two.
\begin{enumerate}
\item[\textup{(i)}] If $c^m$ is good, then
\[
 \begin{aligned}
 H_q^{\rm loc}(\TT\cdot c^m;\mathbb K)
 &\cong H^q_{\rm loc}(\TT\cdot c^m;\mathbb K)\\
 &\cong\begin{cases}
 \mathbb K,&q\in\{i(c^m),i(c^m)+1\},\\
 0,&\text{otherwise},
 \end{cases}\\
 H^q_{\TT,{\rm loc}}(\TT\cdot c^m;\Q)
 &\cong\begin{cases}
 \Q,&q=i(c^m),\\
 0,&\text{otherwise}.
 \end{cases}
 \end{aligned}
\]
\item[\textup{(ii)}] If $c^m$ is bad, then
\[
 H_*^{\rm loc}(\TT\cdot c^m;\mathbb K)
 =H^*_{\rm loc}(\TT\cdot c^m;\mathbb K)
 =H^*_{\TT,{\rm loc}}(\TT\cdot c^m;\Q)=0.
\]
\end{enumerate}
\end{lemma}
\begin{proof}
Choose a $\Z_m$-invariant slice $S$ at $c^m$ in an invariant
tubular neighborhood of $\TT\cdot c^m$. Applying excision
as in the proof of \cite[Proposition~3.2]{BL}, we may compute
all three local groups from the bundle of pairs
\begin{equation}\label{eq:local-bundle}
 \TT\times_{\Z_m}
 \bigl((S\cap\Lambda_{\cR}^{<a}M)\cup\{c^m\},S\cap\Lambda_{\cR}^{<a}M\bigr)
 \longrightarrow\TT/\Z_m.
\end{equation}

Excision and contraction of a short interval of rotations
give an isomorphism of $\Z_m$-modules
\[
 H_*\bigl((S\cap\Lambda_{\cR}^{<a}M)\cup\{c^m\},S\cap\Lambda_{\cR}^{<a}M;\Z\bigr)
 \cong H_*(\Lambda_{\cR}^{<a}M\cup\{c^m\},\Lambda_{\cR}^{<a}M;\Z).
\]
Choose a regular value $b>a$ and a
sufficiently large multiple $k$ of $m$. The deformation onto
broken geodesics from Section~\ref{sec:loopcomparison} fixes $c^m$ and is $\Z_m$-equivariant. Hence the right-hand side is isomorphic,
as a $\Z_m$-module, to $H_*(\Lambda(k,a)\cup\{c^m\},\Lambda(k,a);\Z)$.
The restriction of $\cE$ to $\Lambda(k,b)$ is smooth near $c^m$
and has the same index and nullity at $c^m$ as $\cE$ on $\Lambda M$. Choose a
$\Z_m$-invariant inner product on $T_{c^m}\Lambda(k,b)$ and let
$V^-$ be the sum of the negative eigenspaces of the Hessian
of $\cE|_{\Lambda(k,b)}$ at $c^m$. By the Morse--Bott
lemma, the integral homology of the fiber pair in
\eqref{eq:local-bundle} is concentrated in degree $i(c^m)$, with
an isomorphism of $\Z_m$-modules
\[
 H_{i(c^m)}\bigl((S\cap\Lambda_{\cR}^{<a}M)\cup\{c^m\},S\cap\Lambda_{\cR}^{<a}M;\Z\bigr)
 \cong
 H_{i(c^m)}(V^-,V^-\setminus\{0\};\Z).
\]
The broken geodesics fixed by $\Z_m$ are the $m$th iterates
of broken geodesics with $k/m$ segments. Since iteration pulls
$\cE$ back to $m^2\cE$, the restriction of the Hessian to the fixed
subspace has index $i(c)$. Thus $\dim (V^-)^{\Z_m}=i(c)$.
As in the proof of \cite[Proposition~3.8]{BL}, the generator
$1/m+\Z$ acts on $H_{i(c^m)}(V^-,V^-\setminus\{0\};\Z)$
by $(-1)^{i(c^m)-i(c)}$.

The monodromy of \eqref{eq:local-bundle} around the positively
oriented base circle therefore acts on the degree-$i(c^m)$
cohomology of the fiber pair over $\mathbb K$ by
\[
 T=(-1)^{i(c^m)-i(c)}\operatorname{id}.
\]
On the $E_2$-page of the Serre spectral sequence, only the row
in fiber degree $i(c^m)$ can be nonzero. Since the base is a circle,
the local cohomology groups in degrees $i(c^m)$ and $i(c^m)+1$
are isomorphic to the kernel and cokernel of $T-\operatorname{id}$,
respectively. All other local cohomology groups vanish.
This proves the assertions for ordinary
cohomology since $\operatorname{char}\mathbb K\ne2$. The local
cohomology groups are dual to the corresponding homology groups
over $\mathbb K$.

Applying the Borel construction to \eqref{eq:local-bundle} gives
a bundle over $E\TT/\Z_m$ with the same fiber pair.
Since $\Z_m$ is finite, the Serre spectral sequence with rational
coefficients gives
\[
 H^*_{\TT,{\rm loc}}(\TT\cdot c^m;\Q)
 \cong
 H^*\bigl((S\cap\Lambda_{\cR}^{<a}M)\cup\{c^m\},S\cap\Lambda_{\cR}^{<a}M;\Q\bigr)^{\Z_m}.
\]
If $c^m$ is good, the invariant subspace is one-dimensional
and lies in degree $i(c^m)$. If $c^m$ is bad,
the invariant subspace is zero.
\end{proof}

In Section~\ref{sec:decomposition} we use the local BV operator
to count the finite bars ending at a given critical length.

\begin{lemma}\label{lem:local-bv}
Suppose that $c^m$ is good and let $\mathbb K$ be a field
of characteristic different from two.
With respect to suitable generators, the BV operator
\[
 \Delta\colon H^{i(c^m)+1}_{\rm loc}(\TT\cdot c^m;\mathbb K)
 \longrightarrow H^{i(c^m)}_{\rm loc}(\TT\cdot c^m;\mathbb K)
\]
is multiplication by $m$.
In particular, over $\F$ with $p$ odd, this map is an
isomorphism if $p\nmid m$ and is zero if $p\mid m$.
\end{lemma}
\begin{proof}
Since $c^m$ is good, the monodromy in \eqref{eq:local-bundle}
acts trivially on the cohomology of the fiber pair.
We can therefore choose a class
$x\in H^{i(c^m)}_{\rm loc}(\TT\cdot c^m;\mathbb K)$ whose
restriction to the fiber generates
\[
 H^{i(c^m)}\bigl((S\cap\Lambda_{\cR}^{<a}M)\cup\{c^m\},S\cap\Lambda_{\cR}^{<a}M;\mathbb K\bigr).
\]
The orientation class of $\TT/\Z_m$ pulls back
along the bundle projection in \eqref{eq:local-bundle} to a class
\[
 v\in H^1\bigl(\TT\times_{\Z_m}((S\cap\Lambda_{\cR}^{<a}M)\cup\{c^m\});\mathbb K\bigr).
\]
By the module structure of the Serre spectral sequence,
$v\smile x$ generates
$H^{i(c^m)+1}_{\rm loc}(\TT\cdot c^m;\mathbb K)$.
The quotient map $\TT\to\TT/\Z_m$ has degree $m$, so
$\Delta v=m\cdot 1$.
Since $H^{i(c^m)-1}_{\rm loc}(\TT\cdot c^m;\mathbb K)=0$
by Lemma~\ref{lem:local-circle}, we have $\Delta x=0$. The product rule gives
$\Delta(v\smile x)=m\,x$.
\end{proof}

We now pass from a single critical circle to all the critical
circles at a given length.
Let $a_-<a_+$ be positive regular values of $\cR$ with
a single critical value $a$ between them. Suppose that the critical
set $K_{a}$ at $a$ consists of finitely many critical circles. For
any field $\mathbb K$ we have
\begin{equation}\label{local:split}
 H^*(\Lambda_{\cR}^{<a_+}M,\Lambda_{\cR}^{<a_-}M;\mathbb K)
 \cong\bigoplus_{\TT\cdot c^m\subset K_{a}}
 H^*_{\rm loc}(\TT\cdot c^m;\mathbb K),
\end{equation}
where the sum runs over the distinct critical circles of
length $a$. Under \eqref{local:split}, $\Delta$ acts on each
summand by the local BV operator. The analogous decompositions
hold in ordinary homology and in rational equivariant cohomology.

Indeed, consider the inclusions of pairs
\[
 (\Lambda_{\cR}^{<a}M\cup K_{a},\Lambda_{\cR}^{<a}M)\longrightarrow (\Lambda_{\cR}^{<a_+}M,\Lambda_{\cR}^{<a}M)
             \longleftarrow (\Lambda_{\cR}^{<a_+}M,\Lambda_{\cR}^{<a_-}M).
\]
Choose a regular value
$b>a_+$ and take $k$ sufficiently large and divisible by the
multiplicity of each critical circle in $K_a$. The deformation
of $\Lambda_{\cR}^{<b}M$ onto $\Lambda(k,b)$ fixes $K_a$ pointwise
and preserves all lower sublevels. For $0<b'<b$, we have
$\Lambda(k,b')=\Lambda(k,b)\cap\Lambda_{\cR}^{<b'}M$.
It therefore suffices to show that both inclusions in the diagram
\[
 (\Lambda(k,a)\cup K_{a},\Lambda(k,a))\longrightarrow
 (\Lambda(k,a_+),\Lambda(k,a))
 \longleftarrow (\Lambda(k,a_+),\Lambda(k,a_-))
\]
induce isomorphisms in integral homology. The assertion for the first
inclusion follows from the deformation in
\cite[proof of Proposition~3.13]{BL}. For the second, there are
no critical values in $[a_-,a)$. The deformation lemma gives
$H_*(\Lambda(k,b'),\Lambda(k,a_-);\Z)=0$ for $a_-<b'<a$.
Passing to the direct limit as $b'\uparrow a$ gives
$H_*(\Lambda(k,a),\Lambda(k,a_-);\Z)=0$.
The long exact sequence of the triple
$(\Lambda(k,a_+),\Lambda(k,a),\Lambda(k,a_-))$ then shows that
the second inclusion induces an isomorphism in integral homology.

Since the original inclusions are $\TT$-equivariant, the
induced isomorphisms in cohomology commute with $\Delta$. Comparison
of the Serre spectral sequences gives isomorphisms in Borel
cohomology as well. Excision in disjoint invariant
neighborhoods of the critical circles now gives \eqref{local:split}
and the corresponding decompositions in homology and equivariant
cohomology.

\subsection{Persistence modules and barcodes}\label{sec:barcode-counts}

To relate the local homology computed in
Section~\ref{sec:local-homology} to the bar endpoints in the
filtered homology of $(\Lambda M,M)$, we first recall the
interval decomposition theorem for persistence modules.

Let $\mathbb K$ be a field. A \emph{persistence module} $V$ over
$\mathbb K$ indexed by $(0,\infty)$ consists of a family of
$\mathbb K$-vector spaces $V(a)$, $a>0$, and linear maps
$\varphi_{a,b}\colon V(a)\to V(b)$ for $0<a\le b$ such that
\[
 \varphi_{a,a}=\operatorname{id}_{V(a)},\qquad
 \varphi_{b,c}\circ\varphi_{a,b}=\varphi_{a,c}
 \quad(0<a\le b\le c).
\]
The maps $\varphi_{a,b}$ are the \emph{structure maps} of $V$.
The module is \emph{$q$-tame} if $\varphi_{a,b}$ has finite rank
whenever $a<b$, and \emph{lower semicontinuous} if the natural map
\[
 \varinjlim_{0<b<a}V(b)\longrightarrow V(a)
\]
is an isomorphism for every $a>0$
(see \cite[pp.~117--118]{Schmahl}).

For each nonempty interval $I\subseteq(0,\infty)$, the
\emph{interval module} $\mathbb K_I$ is given by
\[
 \mathbb K_I(a)=
 \begin{cases}
  \mathbb K,&a\in I,\\
  0,&a\notin I.
 \end{cases}
\]
Its structure map from $a$ to $b$ is the identity if both
$a$ and $b$ belong to $I$ and zero otherwise.

By Schmahl's structure theorem \cite[Theorem~1.2]{Schmahl},
every $q$-tame lower semicontinuous persistence module $V$
indexed by $(0,\infty)$ admits a decomposition
\[
 V\cong\bigoplus_{\alpha\in A} \mathbb K_{I_\alpha}.
\]
Each summand is itself lower semicontinuous, so $I_\alpha$
is either $(b,d]$ with $0\le b<d<\infty$ or $(b,\infty)$ with
$b\ge0$ (see \cite[Lemmas~3.1--3.2]{Schmahl}).
The multiset of intervals is uniquely determined by $V$
(see \cite[p.~118]{Schmahl}). We call it the \emph{barcode}
of $V$ and its elements \emph{bars}.
A finite bar $(b,d]$ begins at $b$ and ends at $d$.
An infinite bar $(b,\infty)$ begins at $b$.

We now apply this decomposition to the free loop space.
Let $F$ be any Finsler metric on $M$ and fix a prime $p$.
We take $\mathbb K=\F$. For each degree $q$, the groups
\[
 V_q(a)\coloneqq H_q(\Lambda_{\cR}^{<a}M,M;\F),\qquad a>0,
\]
together with the maps induced by inclusion, form a persistence
module $V_q$. To see that $V_q$ is $q$-tame, fix $0<a<b$ and
choose a regular value $c\in(a,b)$ of $\cR$. The structure map
$V_q(a)\to V_q(b)$ factors through $V_q(c)$, which is
finite-dimensional by Section~\ref{sec:loopcomparison}.
Since the sublevels are open and every singular chain has compact
support, the natural maps
\[
 \varinjlim_{0<b<a} V_q(b)\longrightarrow V_q(a),\qquad
 \varinjlim_{a\to\infty} V_q(a)\longrightarrow H_q(\Lambda M,M;\F)
\]
are isomorphisms. The first isomorphism gives lower
semicontinuity. Thus $V_q$ admits the interval decomposition above.

We assign degree $q$ to the bars of $V_q$. All their left
endpoints are strictly positive. Indeed, for sufficiently small
$a>0$ we may take $k=1$ in Section~\ref{sec:loopcomparison}.
Then $\Lambda(1,a)=M$, so $V_q(a)=0$. By the deformation lemma,
the relative homology vanishes with any coefficients below
the first positive critical length.

We count bars with multiplicity and suppress the dependence of
the counts on $p$.
Let $T_q(a)$ and $P_q(a)$ denote the numbers of finite and infinite
bars of degree $q$ containing $a$, respectively. In particular,
$P_q(a)$ counts the infinite bars beginning strictly below $a$.
By the interval decomposition,
\[
 \dim_{\F} V_q(a)=T_q(a)+P_q(a).
\]
Let $\iota_a\colon(\Lambda_{\cR}^{<a}M,M)\hookrightarrow(\Lambda M,M)$
be the inclusion. In the direct limit, the finite bars contribute
zero and each infinite bar contributes one copy of $\F$. Hence
\[
 T_q(a)=\dim_{\F}\ker(\iota_a)_*,\qquad
 P_q(a)=\dim_{\F}\im(\iota_a)_*,
\]
where $(\iota_a)_*$ acts on homology in degree $q$ over $\F$.
At a positive regular value $a$ both counts are finite and vanish
in all sufficiently large degrees by Section~\ref{sec:loopcomparison}.
We also put
\[
 T_{\bar q}(a)\mathrel{\coloneqq}\sum_{j\equiv q\pmod 2}T_j(a)
 \qquad(a>0).
\]

For the rest of this subsection, assume that $F$ is bumpy and
$\cN(M,F)<\infty$. Only finitely many critical lengths lie in any
bounded interval. By the deformation lemma, the module is locally
constant away from these lengths, so every finite endpoint is a
critical length. At a critical length $a$, the map $V_q(b)\to V_q(a)$
is an isomorphism for regular $b<a$ sufficiently close to $a$,
by the direct limit description above. Thus $V_q(a)$ is
finite-dimensional at every level.

To compare bar endpoints with good iterates, we grade the
endpoints as in \cite[Lemma~2.15]{CGG}.
For a bar of degree $q$, the left endpoint has degree $q$.
If the bar is finite, its right endpoint has degree $q+1$.

For $a>0$, we denote by $\mathfrak t_q^+(a)$ the number of
finite bars of degree $q$ that begin at $a$ and by
$\mathfrak t_{q+1}^-(a)$ the number that end at $a$.
We write $\mathfrak p_q(a)$ for the number of infinite bars
of degree $q$ beginning at $a$ and $\mathfrak m_q(a)$ for
the number of good iterates of index $q$ and length $a$.
All four counts vanish if $a$ is a regular value.
We set all counts in negative degrees equal to zero.
We also have $\mathfrak t_0^-(a)=0$ since no bar has degree $-1$.

To count finite bar endpoints and good iterates strictly
below $a$, we put
\[
 T_q^+(a)\coloneqq\sum_{b<a}\mathfrak t_q^+(b),\qquad
 T_{q+1}^-(a)\coloneqq\sum_{b<a}\mathfrak t_{q+1}^-(b),\qquad
 M_q(a)\coloneqq\sum_{b<a}\mathfrak m_q(b),
\]
where the sums run over positive critical lengths.
A finite bar $(b,d]$ contains $a$ precisely when $b<a\le d$.
Thus
\[
 T_q(a)=T_q^+(a)-T_{q+1}^-(a),\qquad
 P_q(a)=\sum_{b<a}\mathfrak p_q(b).
\]

We write $T_q$ for the total number of finite bars of degree $q$.
By definition and \eqref{eq:mb},
\[
 T_q=\sum_b\mathfrak t_q^+(b)=\sum_b\mathfrak t_{q+1}^-(b),
 \qquad M_q=\sum_b\mathfrak m_q(b).
\]
Counting all infinite bars of degree $q$ gives
\[
 \lim_{a\to\infty}P_q(a)=\sum_b\mathfrak p_q(b)=\dim_{\F}H_q(\Lambda M,M;\F).
\]

Assume in addition that $p$ is odd. We compute the number of
endpoints of degree $q$ at a critical length $b>0$ in terms of
the good iterates of length $b$. Choose regular values
$0<b_-<b<b_+$ so that $b$ is the only critical length in
$(b_-,b_+)$, and let $f_j\colon V_j(b_-)\to V_j(b_+)$ be the
structure map. The long exact sequence of the triple
$(\Lambda_{\cR}^{<b_+}M,\Lambda_{\cR}^{<b_-}M,M)$ gives a
short exact sequence
\[
 0\longrightarrow\coker f_q
 \longrightarrow H_q(\Lambda_{\cR}^{<b_+}M,\Lambda_{\cR}^{<b_-}M;\F)
 \longrightarrow\ker f_{q-1}\longrightarrow 0.
\]
By the interval decomposition, $\dim_{\F}\coker f_q$ counts
the bars of degree $q$ beginning at $b$, while
$\dim_{\F}\ker f_{q-1}$ counts the bars of degree $q-1$
ending at $b$. Thus
\[
 \dim_{\F}\coker f_q=\mathfrak t_q^+(b)+\mathfrak p_q(b),
 \qquad
 \dim_{\F}\ker f_{q-1}=\mathfrak t_q^-(b).
\]
This explains why we assign degree $q$ to the right endpoint
of a bar of degree $q-1$.

On the other hand, by the homology version of \eqref{local:split}
and Lemma~\ref{lem:local-circle}, each good iterate of length $b$
and index $i$ contributes one dimension to the relative homology
in each of degrees $i$ and $i+1$, while bad iterates contribute
nothing. Comparing the two expressions for the dimension of
the middle term gives
\begin{equation}\label{eq:local-endpoints}
 \mathfrak t_q^+(b)+\mathfrak p_q(b)+\mathfrak t_q^-(b)
 =\mathfrak m_q(b)+\mathfrak m_{q-1}(b).
\end{equation}
Let $a$ be a positive regular value. Summing
\eqref{eq:local-endpoints} over $b<a$ and subtracting
$T_q^-(a)+T_{q+1}^-(a)$ from both sides, we obtain
\begin{equation}\label{eq:filtered-count}
 \begin{aligned}
 \dim_{\F}H_{q}(\Lambda_{\cR}^{<a}M,M;\F)
 &{}=T_q(a)+P_q(a)\\
 &{}=M_q(a)+M_{q-1}(a)-T_{q+1}^-(a)-T_q^-(a).
 \end{aligned}
\end{equation}

\subsection{Betti numbers and finite bars}\label{x:sec:top}\label{sec:reference}

To determine $T_j$ for $j\equiv n-1\pmod 2$, we shall sum
\eqref{eq:local-endpoints} over all critical lengths. We first
compare the rational Betti numbers of $(\Lambda M,M)$ and
$(\Lambda M/\TT,M)$.

For the rest of this section we assume that $M$ satisfies
\eqref{intro:params}. Thus $n=dh$, and $h=1$ if $d$ is odd.
Put $D\mathrel{\coloneqq}d(h+1)-2=n+d-2$.
Then $D$ is even and $D>n-1$.

With $b_q$ as in Section~\ref{intro:results}, we denote the rational
Betti numbers of the two pairs by
\[
 b_q=\dim_\Q H_q(\Lambda M/\TT,M;\Q),\qquad
 P_q\coloneqq \dim_\Q H_q(\Lambda M,M;\Q).
\]
By \cite[Theorem~2.4 and Remark~2.5(a)]{Ra89}, for $q\ge0$ with
$q\equiv n-1\pmod 2$, we have
\begin{equation}\label{eq:both-betti}
 b_q=
 \begin{cases}
 \left\lfloor(q+1)/d\right\rfloor,&0\le q<n,\\
 h+1,&q\ge n,\ n\text{ odd},\ (n-1)\mid q,\\
 h+1,&q\ge n,\ n\text{ even},\ q\equiv id-1\pmod D
       \text{ for some }1\le i\le h,\\
 h,&\text{otherwise}.
 \end{cases}
\end{equation}
We also have
\begin{equation}\label{loop:betti}
 b_q=0\quad(q\equiv n\pmod 2),\qquad
 b_{q+D}=b_q\quad(q\ge n).
\end{equation}
By \eqref{eq:both-betti}, each period of length $D$ contains
$D/2$ nonzero terms, each equal to $h$ or $h+1$. The value
$h+1$ occurs twice if $n$ is odd and $h$ times if $n$ is even.
Thus
\begin{equation}\label{eq:K-betti}
 \sum_{j=q}^{q+D-1}b_j=K(M)\qquad(q\ge n).
\end{equation}

Since evaluation at zero gives a retraction of $\Lambda M$ onto
the constant loops, the long exact sequence of the pair
$(\Lambda M,M)$ gives the splitting
\begin{equation}\label{loop:ord-rel}
 H_q(\Lambda M;\Z)\mathrel{\cong} H_q(\Lambda M,M;\Z)\oplus H_q(M;\Z).
\end{equation}
Removing the constant-loop classes from the bases in
\cite[proof of Proposition~5.2]{W} gives $P_q=1$ precisely in the
following degrees, and $P_q=0$ otherwise.
\[
 \begin{array}{ll}
 n\text{ odd}: & n-1,\quad m(n-1),\ m(n-1)+1 \quad(m\ge2),\\
 n\text{ even}: & id-1,\quad mD+id-1,\ mD+id
                       \quad(1\le i\le h,\ m\ge1).
 \end{array}
\]
Comparison with \eqref{eq:both-betti} gives
\begin{equation}\label{x:eq:g}
 P_q=P_{q+1}=b_q-h
 \qquad(q>n,\ q\equiv n-1\pmod 2).
\end{equation}
Setting $b_q=0$ and $P_q=0$ for $q<0$,
we obtain
\begin{equation}\label{main:gysin}
 b_q-b_{q-2}=P_q-P_{q-1}
 \qquad(q\equiv n-1\pmod 2).
\end{equation}
For $q<n$ both sides are one if $q=id-1$ for some
$1\le i\le h$ and zero otherwise. For $q>n$ the identity
follows from \eqref{x:eq:g}, using $b_{n-1}=h$ and
$P_n=0$ when $q=n+1$.

By \cite[Proposition~5.3]{W} and duality over $\F$ and $\Q$,
for every sufficiently large prime $p$ we have
\begin{equation}\label{lift:ordinary}
 \dim_{\F}H_q(\Lambda M,M;\F)=P_q
 \qquad\text{for all }q.
\end{equation}

\begin{proposition}\label{prop:finite-bars}
Let $F$ be bumpy and suppose that $\cN(M,F)<\infty$. For every
sufficiently large odd prime $p$ we have
\begin{equation}\label{main:finite}
 T_j=M_j-b_j\qquad(j\equiv n-1\pmod 2).
\end{equation}
\end{proposition}
\begin{proof}
Combining \eqref{lift:ordinary} with the direct limit formula
in Section~\ref{sec:barcode-counts} gives
\[
 P_j=\dim_{\F}H_j(\Lambda M,M;\F)
 =\lim_{a\to\infty}P_j(a)=\sum_b\mathfrak p_j(b).
\]
By Section~\ref{sec:indices}, only finitely many critical
lengths contribute to \eqref{eq:local-endpoints} in any fixed
degree $j$. Thus $T_j$ is finite.
Summing \eqref{eq:local-endpoints} over all critical
lengths, we obtain
\begin{equation}\label{rec}
 T_j+T_{j-1}=M_j+M_{j-1}-P_j\qquad\text{for all }j.
\end{equation}
For $j\equiv n-1\pmod 2$, subtracting \eqref{rec} in degree
$j-1$ from the same identity in degree $j$ and using
\eqref{main:gysin} gives
\[
 T_j-T_{j-2}=(M_j-b_j)-(M_{j-2}-b_{j-2}).
\]
Since all terms vanish in negative degrees, induction on $j$
gives \eqref{main:finite}.
\end{proof}

\subsection{The Pontryagin product and the based loop coproduct}\label{sec:based-homology}

In Section~\ref{sec:lengthproof} we estimate the lengths of finite
bars and the left endpoints of infinite bars by concatenating and
cutting based loops.
Fix an orientation of $M$ and a basepoint $o\in M$.
The based loop space at $o$ is
\[
 \Omega_o M\coloneqq\Lambda M\cap P_oM
 =\{\eta\in\Lambda M\mid\eta(0)=o\}.
\]
We identify $o$ with the constant loop at $o$.
In this subsection we take coefficients in $\F$ for a sufficiently
large prime $p$. Recall that $D=n+d-2$.

We denote the Pontryagin product on $H_*(\Omega_o M)$ by
juxtaposition. It is induced by concatenation of based loops.
By \cite[Corollary~2.5 and Lemma~2.9]{W}, we have an isomorphism
of graded algebras
\begin{equation}\label{eq:basedgrading}
 H_*(\Omega_o M;\F)\cong
 \begin{cases}
   \F[y],&h=1,\quad |y|=n-1,\\
   \bigwedge(\alpha)\otimes\F[y],&h>1,\quad |\alpha|=d-1,\quad |y|=D.
 \end{cases}
\end{equation}
Here $\F[y]$ denotes the free associative algebra on $y$,
even when $|y|$ is odd. In particular, $\dim_{\F} H_j(\Omega_o M)\le1$
for every $j$.
For $h>1$, let $\alpha^*\in H^{d-1}(\Omega_o M)$ be dual to $\alpha$.
By \cite[Lemma~2.6]{W},
\begin{equation}\label{eq:based-cap}
 \alpha^*\cap(\alpha y^j)=y^j\qquad(j\ge0).
\end{equation}

The Goresky--Hingston coproduct on $H_*(\Omega_o M,\{o\})$
is defined by cutting a based loop at a return to $o$.
Following Wang \cite[Section~2.3]{W}, we use Clivio's lift
of this coproduct to absolute homology. Under the K\"unneth
isomorphism, this lift takes the form
\[
 \vee\colon H_j(\Omega_o M)\longrightarrow
 \bigoplus_{k+\ell=j+1-n} H_k(\Omega_o M)\otimes H_\ell(\Omega_o M).
\]
In Section~\ref{sec:lengthproof} we use only the components of
$\vee$ in bidegrees $(k,\ell)$ with $k,\ell>0$. In these
bidegrees the natural maps from absolute to relative homology
are isomorphisms and identify the two coproducts
\cite[Proposition~2.12]{Clivio}.

The following formulas use Wang's sign convention
\cite[(2.4)]{W} for the Sullivan relation
\cite[Proposition~3.13]{Clivio}.
For $h=1$, we choose $y$ as in \cite[Lemma~2.9]{W}, so that
\begin{equation}\label{eq:based-beta}
 \vee(y^k)=\sum_{\substack{i+j=k-1\\ i,j\ge0}}
 (-1)^{i(n-1)}y^i\otimes y^j\qquad(k\ge1).
\end{equation}
For $h>1$, Wang \cite[(2.5) and Lemma~2.7]{W} proved that
there exists $\kappa\in\F^\times$ such that for every $k\ge1$,
\begin{equation}\label{eq:based-y}
 \begin{aligned}
  \vee(y^k)&=\kappa\sum_{\substack{i+j=k-1\\ i,j\ge0}}
  \bigl(\alpha y^i\otimes y^j-y^i\otimes\alpha y^j\bigr),\\
  \vee(\alpha y^k)&=\kappa\sum_{\substack{i+j=k-1\\ i,j\ge0}}
  \alpha y^i\otimes\alpha y^j.
 \end{aligned}
\end{equation}

\section{Length estimates for the free loop space}\label{sec:lengthproof}

\subsection{The length filtration and critical levels}\label{sec:length-critical}

In this section we prove the following proposition, which we
shall use in Section~\ref{sec:excess}.

\begin{proposition}\label{x:l:depth}
Let $M$ be a closed simply connected manifold of dimension
$n\ge3$ satisfying \eqref{intro:params}, and let $F$ be an arbitrary
Finsler metric on $M$. Then for every sufficiently large prime $p$,
the barcode of the persistence module
$\bigl(H_*(\Lambda_{\cR}^{<b}M,M;\F)\bigr)_{b>0}$
has the following properties.
\begin{enumerate}
\renewcommand{\theenumi}{\roman{enumi}}
\renewcommand{\labelenumi}{\textup{(\theenumi)}}
\item\label{it:depth-finite}
There exists a constant $C_{\F}<\infty$ such that every finite
bar has length at most $C_{\F}$.
\item\label{it:depth-infinite}
There exist constants $s_{\F}>0$ and $e_{\F}\ge0$ such that
every infinite bar $(a,\infty)$ of degree $j$ satisfies
\[
 |a-s_{\F}j|\le e_{\F}.
\]
\end{enumerate}
\end{proposition}

In the Riemannian case, both estimates follow from
\cite[Theorem~3.1]{W} for $n\ge2$ and from
\cite[Theorem~B]{CDZ} for $n\ge4$.
On $S^n$ ($n\ge3$), if $\cN(S^n,F)<\infty$ and every prime closed
geodesic has nonzero mean index, Shelukhin and Zhang
\cite[Theorem~B(i)]{SZ} bound the lengths of finite bars in
filtered symplectic homology uniformly over all fields.
By the filtered Viterbo isomorphism (see \cite[pp.~46--47]{COS})
and the splitting induced by evaluation at zero, the same bound
holds in part~\hyperref[it:depth-finite]{\textup{(\ref*{it:depth-finite})}}.
For arbitrary Finsler metrics on $S^n$ ($n\ge3$),
part~\hyperref[it:depth-infinite]{\textup{(\ref*{it:depth-infinite})}}
follows over any field from the resonance theorem of Hingston
and Rademacher \cite[Theorem~1.1]{HR}.
For $\mathbb CP^h$ ($h\ge2$), $\mathbb HP^h$ ($h\ge1$) and
$\mathbb OP^2$ ($h=2$), Cieliebak, Oancea and Shelukhin
\cite[Theorem~6.1]{COS} proved the analogous resonance theorem
in prime characteristic $h+1$.

We adapt Wang's argument in \cite[Theorem~3.1]{W} to possibly
irreversible Finsler metrics. By Lemma~\ref{lem:length-comparison},
it suffices to prove Proposition~\ref{x:l:depth} with $\cR$
replaced by $\cL$.

For the remainder of this section, let $M$, $F$ and $p$ be as in
Proposition~\ref{x:l:depth}. We work over $\F$ and use the
basepoint $o$ chosen in Section~\ref{sec:based-homology}.

Unless otherwise specified, we measure lengths with respect to $F$.
Fix an auxiliary Riemannian metric $g$ on $M$. By compactness
of $M$, $F$ and $|\cdot|_g$ are uniformly equivalent. Rescaling
$g$ if necessary, we may assume that $F(v)\le |v|_g$ for all
$v\in TM$.

For $b\in\R$, we say that a chain $c$ in $\Lambda M$
\emph{lies below $b$} if
$\operatorname{supp}c\subseteq\Lambda_{\cL}^{<b}M$.

To prove Proposition~\ref{x:l:depth}, we first establish two
estimates for the based loop space $\Omega_o M$ and then extend
them to $\Lambda M$ by a Mayer--Vietoris argument. For each
subspace $U\subseteq\Lambda M$ considered in the proof, we shall
show that, for all $b>0$ and $j\ge0$,
\begin{gather}
 \ker\bigl[H_j(U\cap\Lambda_{\cL}^{<b}M)\to H_j(U)\bigr]
 \subseteq
 \ker\bigl[H_j(U\cap\Lambda_{\cL}^{<b}M)\to
 H_j(U\cap\Lambda_{\cL}^{<b+C_{\F}(U)}M)\bigr],
 \label{eq:fill-kernel}\\
 H_j(U\cap\Lambda_{\cL}^{<b}M)\longrightarrow H_j(U)
 \quad
 \begin{cases}
  \text{is zero} & \text{if } b<s_{\F}j-e_{\F}(U),\\
  \text{is onto} & \text{if } b>s_{\F}j+e_{\F}(U).
 \end{cases}
 \label{eq:birth-window}
\end{gather}
Here $C_{\F}(U)$ and $e_{\F}(U)$ are nonnegative constants
that may depend on $U$, whereas the slope $s_{\F}>0$ is
independent of $U$.

We begin with \eqref{eq:birth-window} for $U=\Omega_o M$.
For a nonzero class $z\in H_j(\Omega_o M)$, we define its
\emph{critical level} with respect to the length filtration by
\[
 \crl(z)\coloneqq\inf\bigl\{b>0\mid z\in
 \im\bigl[H_j(\Omega_o M\cap\Lambda_{\cL}^{<b}M)
 \longrightarrow H_j(\Omega_o M)\bigr]\bigr\}.
\]
If $j>0$, then $\crl(z)>0$, since all sufficiently short based
loops are contained in a fixed strongly convex $g$-ball
centered at $o$.

We now estimate $\crl(z)$ using the Pontryagin product and the
based loop coproduct.

\begin{lemma}\label{lem:based-resonance}
For $U=\Omega_o M$, there exist constants $s_{\F}>0$ and
$e_{\F}(U)\ge0$ such that
\[
 \big|\crl(z)-s_{\F}j\big|\le e_{\F}(U)
\]
for every $j\ge0$ and every nonzero class $z\in H_j(U)$.
\end{lemma}

\begin{proof}
We follow Wang's argument in \cite[Lemma~3.3]{W}.
The assertion is immediate in degree zero since $\crl(1)=0$.
By \eqref{eq:basedgrading}, it therefore suffices to estimate
the critical levels of $y^i$ and, when $h>1$, of
$\alpha y^{i-1}$ for $i\ge1$.

Let $z,z',w\in H_*(\Omega_o M)$ be nonzero homogeneous classes.
Since length is additive under concatenation, we have
\begin{equation}\label{eq:cr-product}
 \crl(zz')\le\crl(z)+\crl(z')\qquad\text{whenever }zz'\ne0.
\end{equation}

Suppose now that $|z|,|z'|>0$ and that the component of
$\vee(w)$ in bidegree $(|z|,|z'|)$ is nonzero.
When we cut a based loop at a time when it returns to $o$,
neither of the two segments is reversed. Hence the sum of
their $F$-lengths equals the $F$-length of the original loop,
even if $F$ is irreversible. The support argument in the proof
of \cite[Lemma~3.2]{W} therefore applies and yields
\begin{equation}\label{eq:cr-coproduct}
 \crl(w)\ge\crl(z)+\crl(z').
\end{equation}

By \eqref{eq:cr-product}, the sequence $(\crl(y^i))_{i\ge1}$
is subadditive. Hence Fekete's lemma gives
\begin{equation}\label{eq:cr-slope}
 A\coloneqq\lim_{i\to\infty}\frac{\crl(y^i)}{i}
 =\inf_{i\ge1}\frac{\crl(y^i)}{i}.
\end{equation}
In particular, $\crl(y^i)\ge iA$ for every $i\ge1$.

Suppose first that $h=1$. To bound $\crl(y^i)$ from above,
we combine \eqref{eq:based-beta} and \eqref{eq:cr-coproduct}
to obtain
\begin{equation}\label{eq:cr-power}
 \crl(y^{i+k+1})\ge\crl(y^i)+\crl(y^k)
 \qquad(i,k\ge1).
\end{equation}
Fix $i\ge1$. Iterating \eqref{eq:cr-power} gives
$\crl(y^{m(i+1)-1})\ge m\crl(y^i)$ for every $m\ge1$.
Dividing by $m$ and using \eqref{eq:cr-slope}, we obtain
\begin{equation}\label{eq:cr-upper}
 \crl(y^i)\le
 \lim_{m\to\infty}\frac{\crl(y^{m(i+1)-1})}{m}
 =(i+1)A.
\end{equation}
In particular, $A\ge\crl(y)/2>0$.
Combining \eqref{eq:cr-slope} with \eqref{eq:cr-upper},
we obtain
\[
 0\le\crl(y^i)-iA\le A\qquad(i\ge1).
\]
Since $|y^i|=i(n-1)$, we may take $s_{\F}=A/(n-1)$
and $e_{\F}(U)=A$.

Suppose now that $h>1$. By \eqref{eq:based-y}, the coefficient
of $\alpha y^{i-1}\otimes\alpha y^{k-1}$ in
$\vee(\alpha y^{i+k-1})$ is $\kappa\ne0$ for all $i,k\ge1$.
It follows from \eqref{eq:cr-coproduct} that the sequence
$(\crl(\alpha y^{i-1}))_{i\ge1}$ is superadditive.

Since capping with $\alpha^*$ does not enlarge supports,
\eqref{eq:based-cap} gives the first inequality below.
The second follows from \eqref{eq:cr-product}.
\begin{equation}\label{eq:cr-comparison}
 \crl(y^{i-1})\le\crl(\alpha y^{i-1})
 \le\crl(y^{i-1})+\crl(\alpha)\qquad(i\ge1).
\end{equation}

By \eqref{eq:cr-slope}, both bounds in \eqref{eq:cr-comparison}
converge to $A$ after division by $i$.
Since the sequence $(\crl(\alpha y^{i-1}))_{i\ge1}$ is
superadditive, Fekete's lemma gives
\begin{equation}\label{eq:cr-alpha}
 A=\lim_{i\to\infty}\frac{\crl(\alpha y^{i-1})}{i}
 =\sup_{i\ge1}\frac{\crl(\alpha y^{i-1})}{i}
 \ge\crl(\alpha)>0.
\end{equation}
Combining \eqref{eq:cr-slope}, \eqref{eq:cr-comparison}
and \eqref{eq:cr-alpha}, we obtain
\[
 iA\le\crl(y^i)\le\crl(\alpha y^i)\le(i+1)A
 \qquad(i\ge0).
\]
Since $|y^i|=iD$ and $|\alpha y^i|=iD+d-1<(i+1)D$,
we may take $s_{\F}=A/D$ and $e_{\F}(U)=A$.
\end{proof}

\subsection{Uniform fillings in the based loop space}
\label{sec:based-filling}

We first prove \eqref{eq:fill-kernel} for $U=\Omega_o M$ with
a constant that may depend on the degree $j$
(Lemma~\ref{lem:low-fillings}). We then use the left and right
cuts on based loops to reduce the filling problem to degrees
less than $D$ (Lemma~\ref{lem:based-fillings}).

Recall that $P_o M$ consists of paths ending at $o$.
Given a cycle that bounds in $\Omega_o M$, we first fill
it in $P_o M$ without increasing length. To close up each
path $\eta$ in this filling, we prepend a path from $o$ to
$\eta(0)$. We choose these paths continuously over each
member of an open cover of $M$.

Choose a finite cover of $M$ by strongly convex open
$g$-balls $B_0,\ldots,B_N$, with $B_0$ centered at $o$.
For $x,y\in B_i$, let $[x,y]_g$ denote the unique minimizing
$g$-geodesic from $x$ to $y$, parametrized at constant speed
on $[0,1]$. By strong convexity, $[x,y]_g$ lies in $B_i$.

For each nonempty $J\subseteq\{0,\ldots,N\}$, put
$B_J\coloneqq\bigcap_{i\in J}B_i$. If $B_J\ne\varnothing$,
choose a point $x_J\in B_J$ and a piecewise $g$-geodesic
path $\sigma_J$ from $o$ to $x_J$. For singletons we take
$x_{\{i\}}$ to be the center $x_i$ of $B_i$. We take
$\sigma_{\{0\}}$ to be the constant path at $o$.

We use normalized singular chains over $\F$. We write $*$
for concatenation of paths and for the induced Pontryagin
product on chains in $\Omega_o M$. The reverse of a path
$\sigma$ is denoted by $\sigma^{-1}$.

For $x\in B_J$, define
\begin{equation}\label{eq:auxiliary-paths}
 \sigma_{J,x}\coloneqq\sigma_J*[x_J,x]_g.
\end{equation}
Then $\sigma_{J,x}$ is a path from $o$ to $x$ depending
continuously on $x\in B_J$. We shall also use these paths
in Section~\ref{sec:passage-free}.

To keep track of the choices on overlaps, we use the
\v{C}ech double complex from the proof of \cite[Lemma~7.1]{CDZ}.
Let $\mathrm{ev}_0(\eta)=\eta(0)$ for $\eta\in P_o M$ and put
$\mathcal P_J\coloneqq\mathrm{ev}_0^{-1}(B_J)$.
For $X\subseteq P_o M$, the cover by the sets
$X\cap\mathcal P_{\{i\}}$ gives the double complex
\begin{equation}\label{eq:cech-chains}
 C_{\ell,q}(X)\coloneqq
 \bigoplus_{|J|=\ell+1} C_q(X\cap\mathcal P_J),
 \qquad \ell,q\ge0.
\end{equation}
Here $\ell$ is the \v{C}ech degree and $q$ the singular degree.
A chain in this complex lies below $b$ if every path in the
support of each component has length less than $b$.

The total degree is $\ell+q$ and the differential is
$\partial+\delta$, where $\partial$ is the singular boundary.
On the summand indexed by $J=\{i_0<\cdots<i_\ell\}$ with
$\ell\ge1$, we set
\[
 \delta=(-1)^q\sum_{r=0}^{\ell}(-1)^r(\iota_r)_*,
\]
where $\iota_r$ is the inclusion obtained by omitting $i_r$
from $J$. We set $\delta=0$ in column zero.

The augmentation from the total complex to $C_*(X)$ is the
sum of the maps induced by inclusion in column $0$ and is zero
in all other columns. This augmentation is a quasi-isomorphism.
Indeed, the augmented rows are exact on each simplex
subordinate to the cover, and the inclusion of the subordinate
chains into $C_*(X)$ induces an isomorphism on homology by
the small chains theorem.

\begin{lemma}\label{lem:low-fillings}
For $U=\Omega_o M$ and each $j\ge0$, there exists a constant
$C_j\ge0$ such that \eqref{eq:fill-kernel} holds with $C_j$
in place of $C_{\F}(U)$ for all $b>0$.
\end{lemma}

\begin{proof}
We argue by induction on $j$. Fix $b>0$ and let $z$ be a
$j$-cycle in $U$ that lies below $b$ and bounds in $U$.

We first reduce the problem to a fixed sublevel by constructing
a $j$-cycle $z'$ and a $(j+1)$-chain $c$ in $U$ such that
\begin{equation}\label{eq:low-reduction}
 \partial c=z-z',\qquad
 \operatorname{supp}z'\subseteq\Lambda_{\cL}^{<a}M,\qquad
 \operatorname{supp}c\subseteq\Lambda_{\cL}^{<b+C}M,
\end{equation}
where $a>0$ and $C\ge0$ may depend on $j$ but are independent
of $b$ and $z$. We allow $C$ to increase at each step.
A chain has uniformly bounded length if the lengths of all
paths in its support are bounded independently of $b$ and $z$.

\smallskip
\noindent\emph{Step~1. Length estimates over the intersections $B_J$.}\enspace
For $B_J\ne\varnothing$, the map
\begin{equation}\label{eq:close-paths}
 \mathcal P_J\longrightarrow U,\qquad
 \eta\longmapsto\sigma_{J,\eta(0)}*\eta
\end{equation}
has homotopy inverse $\omega\mapsto\sigma_J^{-1}*\omega$.
Indeed, in the composite on $U$ we contract the retraced
path $\sigma_J*\sigma_J^{-1}$. In the composite on
$\mathcal P_J$, contracting $\sigma_J^{-1}*\sigma_J$ leaves
$[x_J,x]_g*\eta$ up to reparametrization, where $x=\eta(0)$.
Moving the initial point along $[x_J,x]_g$ then gives $\eta$.

Write $f_i$ for \eqref{eq:close-paths} with $J=\{i\}$.
On each nonempty overlap $\mathcal P_{\{i,k\}}$, we
construct a homotopy from $f_i$ to $f_k$. Fix $y\in B_i\cap B_k$ and put
$x(t)=[x,y]_g(t)$ for $x=\eta(0)$.
Replacing $[x_i,x]_g$ by $[x_i,x(t)]_g*[x(t),x]_g$ deforms
$f_i(\eta)$ to $\sigma_{\{i\},y}*[y,x]_g*\eta$ up to
reparametrization, and similarly for $f_k$. Since $M$ is simply connected, the
two fixed paths $\sigma_{\{i\},y}$ and $\sigma_{\{k\},y}$
are homotopic relative to their endpoints. We may take this
homotopy through piecewise $g$-geodesics of uniformly bounded
length by taking a fine subdivision of the path parameter containing
the breakpoints of both paths and joining successive points
by short geodesics.

We parametrize the pieces on fixed subintervals and shrink
a subinterval to a point only when the corresponding segment
is constant. Thus the homotopies are continuous in $W^{1,2}$.
Only auxiliary paths are reversed. Since the cover is finite
and $F\le|\cdot|_g$, all these maps and homotopies increase
$\cL$ by at most a common constant $K$.

For $0\le q<j$, consider a $q$-cycle in $\mathcal P_J$
that lies below $r>0$ and bounds in $\mathcal P_J$. Its image under
\eqref{eq:close-paths} bounds in $U$ below $r+K+C_q$ by
induction. Mapping this filling back by the homotopy inverse
and adding the prism from the composite to the identity gives
a filling in $\mathcal P_J$ below $r+C_q+2K$.

By \eqref{eq:basedgrading} and \eqref{eq:close-paths},
$H_q(\mathcal P_J)$ is finite-dimensional. For $0\le q<j$
and each nonempty $B_J$, choose cycles representing a basis
of this group. The union of their supports is compact, so
all linear combinations of these cycles have uniformly
bounded length.

\smallskip
\noindent\emph{Step~2. A filling in the \v{C}ech double complex.}\enspace
Put $X=\{\eta\in P_o M\mid\cL(\eta)<b\}$. The homotopy
$h_s(\eta)(t)=\eta(s+(1-s)t)$, $0\le s\le1$, contracts $X$
to the constant path at $o$ without increasing length.
Thus $z$ bounds in $X$. This also holds for $j=0$ since
the coefficients of $z$ then sum to zero.

Since $o\in B_0$, we may regard $z$ as a cycle in the
summand of $C_{0,j}(X)$ indexed by $\{0\}$.
The augmentation induces an isomorphism on homology,
so $z$ bounds in the total complex. Thus there are chains
$u_\ell\in C_{\ell,j+1-\ell}(X)$, $0\le\ell\le j+1$,
satisfying
\begin{equation}\label{eq:cech-boundary}
 \partial u_0+\delta u_1=z,\qquad
 \partial u_\ell=-\delta u_{\ell+1}\quad(1\le\ell\le j+1),
\end{equation}
where $u_{j+2}=0$ (cf.~\cite[(7.2)]{CDZ}).

We now work in the double complex for $P_o M$. Starting
with $\ell=j+1$ and proceeding down to $\ell=2$, we modify
$u_\ell$ so that it has uniformly bounded length, preserving
\eqref{eq:cech-boundary} and keeping the lower columns below
$b+C$. For $j=0$ there is nothing to modify.

Put $q=j+1-\ell<j$. Since $u_{\ell+1}$ is zero or has
already been modified, $\partial u_\ell=-\delta u_{\ell+1}$
has uniformly bounded length. For $q>0$, Step~1 in degree
$q-1$ gives a chain $v_\ell$ of uniformly bounded length
with $\partial v_\ell=\partial u_\ell$. For $q=0$, take
$v_\ell=0$. In each summand, add to $v_\ell$ a linear
combination of the basis cycles from Step~1 representing
$[u_\ell-v_\ell]$. Then $v_\ell$ still has uniformly bounded
length and $u_\ell-v_\ell$ bounds in each summand.

Applying Step~1 in degree $q$ to these boundaries gives
$w\in C_{\ell,q+1}(P_o M)$ below $b+C$ with
$\partial w=u_\ell-v_\ell$, after increasing $C$ if necessary.
Subtracting $(\partial+\delta)w$ from the total chain
gives the replacement
\[
 (u_\ell,u_{\ell-1})\longmapsto
 (v_\ell,u_{\ell-1}-\delta w).
\]
Since $\delta$ does not enlarge supports, the new
$u_{\ell-1}$ still lies below $b+C$.

\smallskip
\noindent\emph{Step~3. Filling $z$ in $\Omega_o M$.}\enspace
The singular degree of $u_1$ is $j$, so we apply induction
only to its boundary. For $j>0$, $\partial u_1=-\delta u_2$
now has uniformly
bounded length. Applying Step~1 in degree $j-1$ gives a
chain $v_1$ of uniformly bounded length with
$\partial v_1=\partial u_1$. For $j=0$, take $v_1=0$.
Then $u_1-v_1$ is a $j$-cycle in each summand of column $1$.

Let $f\colon C_{0,*}(P_o M)\to C_*(U)$ be the sum
of the chain maps induced by the $f_i$ and set $z'=f\delta v_1$.
The first identity in \eqref{eq:cech-boundary} gives
\[
 fz=\partial(fu_0)+f\delta(u_1-v_1)+z'.
\]
Writing $Z_{ik}$ for the $\{i,k\}$-component of $u_1-v_1$,
we have
\[
 f\delta(u_1-v_1)=(-1)^j\sum_{i<k}
 \bigl((f_k)_*-(f_i)_*\bigr) Z_{ik}.
\]
Since each $Z_{ik}$ is a cycle, the right-hand side is the
boundary of the signed sum of the prisms given by Step~1.
Shrinking the initial constant segment of $fz$ gives a prism
with boundary $z-fz$. Adding both prism contributions to
$fu_0$ gives a chain $c$ with $\partial c=z-z'$.

Since $v_1$ has uniformly bounded length, $z'$ lies below a
fixed level $a>0$. The bounds on $u_0$ and $u_1$ and the
length estimates in Step~1 show that $c$ lies below $b+C$
after increasing $C$. This proves \eqref{eq:low-reduction}.

It remains to fill $z'$, which bounds in $U$ since $z$ does.
Choose $\lambda\ge1$ such that $|v|_g\le\lambda F(v)$ for
all $v\in TM$. The loops in the support of $z'$ have
$g$-length less than $\lambda a$. By \cite[Lemma~3.6]{W}
applied to $g$, $z'$ bounds a chain $c'$ in $U$ below the
$g$-length level $\lambda a+A_j$, where $A_j$ is independent
of $b$ and $z$. Since $F\le|\cdot|_g$, the
same bound holds for the $F$-length. Thus $c+c'$ fills $z$
below $b+C_j$ with $C_j=\max\{C,\lambda a+A_j\}$.
\end{proof}

To make the filling bound independent of $j$, we reduce
the degree by cutting loops and restore it by the Pontryagin
product. For the free loop space of a Riemannian sphere
$S^n$ with $n\ge3$, a uniform filling estimate over
$\mathbb F_2$ was obtained in
\cite[Theorem~5.4, Proposition~5.6 and Theorem~6.1]{OpenAI}
using the loop product.

We recall Wang's left and right cuts on based loops
\cite[Section~3.3, p.~11]{W}.
Fix $a>0$ and let $\psi\in C^*(\Omega_o M;\F)$ be a
normalized cocycle of positive degree such that
\[
 \left.\psi\right|_{\Omega_o M\cap\Lambda_{\cL}^{<a}M}=0,\qquad
 n+\deg\psi-1\in 2\Z.
\]
Since $F\le|\cdot|_g$, $\psi$ also vanishes on chains
supported on loops of $g$-length less than $a$.

Choose tubular neighborhoods $V_0,V_1$ of the diagonal
in $M\times M$ with $\overline{V_0}\subset V_1$, both invariant
under $(x,y)\mapsto(y,x)$. Take $V_1$ small enough that for each $(x,y)\in V_1$
the unique minimizing $g$-geodesic $[x,y]_g$ has $g$-length
less than $1/2$ and hence $F$-length less than $1/2$ in
either direction.
Let $\tau\in C^n(M\times M;\F)$ be a normalized Thom
cocycle of the diagonal vanishing on simplices disjoint
from $\overline{V_0}$.

Let $I=[0,1]$. Define the evaluation maps
$E_L,E_R\colon I\times\Omega_o M\to M\times M$ by
\[
 E_L(t,\eta)=(\eta(t),o),\qquad E_R(t,\eta)=(o,\eta(t)).
\]
By symmetry, $E_L^{-1}(V_1)=E_R^{-1}(V_1)$. On this set,
let $P(t,\eta)$ and $S(t,\eta)$ be the based loops obtained
by closing the initial and terminal segments of $\eta$ at
time $t$, respectively. Thus
\[
 P(t,\eta)=\eta|_{[0,t]}*[\eta(t),o]_g,\qquad
 S(t,\eta)=[o,\eta(t)]_g*\eta|_{[t,1]}.
\]
In each concatenation, the two paths are linearly
reparametrized on the two halves of $I$.

Let $\pi$ be the projection to normalized chains and $\iota$
its chain section with image $\bigcap_{i=1}^q\ker d_i$ in
degree $q$, where the $d_i$ are the face maps. Write
$\operatorname{Sd}$ for barycentric subdivision on
unnormalized chains and $[I]$ for the identity simplex of $I$.
For a nonnegative integer $r$ and a chain
$c\in C_j(\Omega_o M;\F)$, put
\[
 \mathsf S_r\coloneqq\pi\operatorname{Sd}^r\iota,\qquad
 c_I\coloneqq\pi(\operatorname{Sd}^r[I])\times\mathsf S_r c
 \in C_{j+1}(I\times\Omega_o M;\F).
\]
Choose $r$ large
enough that each product simplex meeting
$E_L^{-1}(\overline{V_0})$ lies in $E_L^{-1}(V_1)$.
The same holds for $E_R$ by symmetry. Simplices disjoint
from $E_L^{-1}(\overline{V_0})$ contribute zero to both cuts.

Evaluating the cochains on the front faces in each cap
product, we define
\begin{equation}\label{eq:based-cuts}
 \begin{aligned}
  \operatorname{cut}^{L}(c)
    &\coloneqq S_*\bigl(P^*\psi\cap(E_L^*\tau\cap c_I)\bigr),\\
  \operatorname{cut}^{R}(c)
    &\coloneqq -P_*\bigl(S^*\psi\cap(E_R^*\tau\cap c_I)\bigr).
 \end{aligned}
\end{equation}
The left cut retains the terminal loop and the right cut
the initial loop. Both lower degree by $n+\deg\psi-1$ and
commute with $\partial$ whenever defined \cite[Lemma~3.4]{W}.

Let $z$ be a $j$-cycle and $z'$ a $k$-cycle in $\Omega_o M$,
with $\min\{j,k\}>\deg\psi$ and $k$ even.
For sufficiently fine subdivisions, the cutting homotopy in
\cite[Lemma~3.5(ii)]{W} gives a chain
$H(z,z')\in C_{j+k-n-\deg\psi+2}(\Omega_o M;\F)$ satisfying
\begin{equation}\label{eq:cut-boundary}
 \partial H(z,z')=
 \operatorname{cut}^{R}(z')*z-z'*\operatorname{cut}^{L}(z).
\end{equation}

Let $c$ be any chain below $b$ in $\Omega_o M$, and suppose
that $z$ and $z'$ in \eqref{eq:cut-boundary} lie below $b$
and $b'$, respectively. For all sufficiently large $r$, we have
\begin{equation}\label{eq:cut-lengths}
 \begin{aligned}
  \operatorname{supp}\bigl(\operatorname{cut}^{L}(c)\bigr)
  \cup \operatorname{supp}\bigl(\operatorname{cut}^{R}(c)\bigr)
  &\subseteq \Lambda_{\cL}^{<b-a+2}M,\\
  \operatorname{supp} H(z,z')
  &\subseteq \Lambda_{\cL}^{<b+b'-a+2}M.
 \end{aligned}
\end{equation}

To prove \eqref{eq:cut-lengths}, let $\gamma$ and $\gamma'$
denote the values of the maps used to pull back $\psi$ and
to push forward the capped chain, respectively.
For a single cut of $\rho\in\operatorname{supp}c$ with
$(\rho(t),o)\in V_1$, the two loops are $P(t,\rho)$ and
$S(t,\rho)$, in one order or the other. The two connecting
arcs have total $F$-length less than $1$, so
\[
 \cL(\gamma)+\cL(\gamma')<\cL(\rho)+1<b+1.
\]

For the term of $H(z,z')$ parametrized by $(s,t)\in I^2$,
take $\xi\in\operatorname{supp}z$ and
$\eta\in\operatorname{supp}z'$ with $(\xi(s),\eta(t))\in V_1$.
As in the proof of \cite[Lemma~3.5]{W}, the two loops are
\[
 \begin{aligned}
  \gamma&=\xi|_{[0,s]}*[\xi(s),\eta(t)]_g*\eta|_{[t,1]},\\
  \gamma'&=\eta|_{[0,t]}*[\eta(t),\xi(s)]_g*\xi|_{[s,1]},
 \end{aligned}
\]
with equal time for the three pieces. Each segment of $\xi$
and $\eta$ is traversed once in its original direction. Thus
\[
 \cL(\gamma)+\cL(\gamma')<\cL(\xi)+\cL(\eta)+1<b+b'+1.
\]
The same bound holds on the two prisms along $s=0$ and $t=1$.
Only the parametrizations change, so the evaluation map and
both lengths are independent of the interpolation parameter.

On each of the finitely many parameter domains before
subdivision, the preimage of $\overline{V_0}$ under the
evaluation map has a compact neighborhood in the preimage
of $V_1$. By uniform continuity on these neighborhoods,
we can take $r$ large enough that $\cL(\gamma)$ varies by
less than $1$ on every product simplex meeting the preimage
of $\overline{V_0}$. If the cap product with $\psi$ is
nonzero, then $\cL(\gamma)\ge a$ somewhere on the simplex,
so $\cL(\gamma)>a-1$ throughout it. Subtracting this lower
bound gives $\cL(\gamma')<b-a+2$ for either cut and
$\cL(\gamma')<b+b'-a+2$ on the square and its two prisms.

Let $\mathsf P_r=\pi h_r\iota$, where $h_r$ is the standard
chain homotopy from the identity to $\operatorname{Sd}^r$.
The two remaining terms of $H(z,z')$ are
\[
 -\operatorname{cut}^{R}(z')*\mathsf P_r z,\qquad
 (\mathsf P_r z')*\operatorname{cut}^{L}(z).
\]
Since $\mathsf P_r$ does not enlarge supports, additivity
of length and the first estimate in \eqref{eq:cut-lengths}
give the bound $b+b'-a+2$ for both terms. For any finite
collection of chains and pairs of cycles as above, we may
use the same $r$ on all factors and their faces.

\begin{lemma}\label{lem:based-fillings}
For $U=\Omega_o M$, there exists a constant $C_{\F}(U)\ge0$
such that \eqref{eq:fill-kernel} holds for all $b>0$ and $j\ge0$.
\end{lemma}

\begin{proof}
For each $0\le j<D$, let $C_j$ be as in
Lemma~\ref{lem:low-fillings}. Set
\begin{equation}\label{eq:low-filling-constant}
 C'_{\F}(U)\coloneqq\max_{0\le j<D} C_j.
\end{equation}
Thus \eqref{eq:fill-kernel} holds with $C'_{\F}(U)$ in every
degree $0\le j<D$.

For $j\ge D$, write $j=mD+i$ with $m\ge1$ and $0\le i<D$.
We shall reduce the filling problem to degrees $i$ and zero.
Following \cite[Lemma~3.7]{W}, we set
\[
 (v_m,w_m)\coloneqq
 \begin{cases}
  (y^{2m},y^{2m-1}),&h=1,\\
  (y^m,\alpha y^{m-1}),&h>1.
 \end{cases}
\]
Then $|v_m|=mD$ is even, $|w_m|=mD-(n-1)>0$ and
$\crl(v_m)-\crl(w_m)\le \crl(y)$.
For $h=1$, this inequality follows from \eqref{eq:cr-product}
since $v_m=w_m y$. For $h>1$, it follows from \eqref{eq:cr-product}
and the first inequality in \eqref{eq:cr-comparison} with $i=m$.

Let $z$ be a $j$-cycle in $U$ that lies below $b>0$ and
bounds in $U$. Choose $0<a<\crl(w_m)$ so close to $\crl(w_m)$
that $\crl(v_m)<a+\crl(y)+1$. Let $z'$ be a cycle representing
$v_m$ below $b'\coloneqq a+\crl(y)+1$.

Since $a<\crl(w_m)$, the image of $w_m$ in
$H_{|w_m|}(U,U\cap\Lambda_{\cL}^{<a}M)$ is nonzero. By
duality over $\F$, there is a normalized cocycle $\psi$ of
degree $|w_m|$ that vanishes on chains below $a$ and satisfies
$\langle[\psi],w_m\rangle\ne0$ (cf.~\cite[proof of Lemma~3.2]{W}).
Thus both cuts lower degree by $n+\deg\psi-1=mD$.

We claim that, after rescaling $\psi$, the right cut of $z'$
represents the unit in $H_0(U)$. Let $u$ be a cycle representing
$v_m y$ and choose a chain $Z$ in $U$ with $\partial Z=z$.
Choose a common $r$ large enough for the cuts of $Z,z,z'$ and
$u$, for \eqref{eq:cut-boundary} with $(u,z')$ and $(z,z')$,
and for the estimates \eqref{eq:cut-lengths} on $z$ and $z'$.
The degree conditions hold since
\[
 \deg\psi=mD-(n-1)<mD=\deg z'
 \le\min\{\deg z,\deg u\}
\]
and $mD$ is even.

By \eqref{eq:based-beta} and \eqref{eq:based-y}, the coefficient
of $w_m\otimes y$ in $\vee(v_m y)$ is $(-1)^{n-1}$ if $h=1$
and $\kappa$ if $h>1$. Both factors have positive degree, so
this nonzero coefficient is unchanged in relative homology.
By \cite[(3.4)]{W}, $\operatorname{cut}^{L}(u)$ pairs
nontrivially with the dual of $y$. Since $y$ spans
$H_{|y|}(U)$ by \eqref{eq:basedgrading}, we may rescale
$\psi$ so that $[\operatorname{cut}^{L}(u)]=y$. With this
choice of $\psi$ for both cuts and $H$, applying
\eqref{eq:cut-boundary} to $(u,z')$ gives
\[
 [\operatorname{cut}^{R}(z')]\,(v_m y)
 =v_m[\operatorname{cut}^{L}(u)]=v_m y\ne0.
\]
Let $1$ denote the constant loop at $o$ viewed as a
$0$-simplex. Since $M$ is simply connected, $H_0(U)$ is
spanned by $[1]$. Hence $[\operatorname{cut}^{R}(z')]=[1]$,
as in \cite[(3.7)]{W}.

We also have $\operatorname{cut}^{L}(z)=\partial\operatorname{cut}^{L}(Z)$.
Thus $\operatorname{cut}^{L}(z)$ and $\operatorname{cut}^{R}(z')-1$
both bound in $U$. By \eqref{eq:cut-lengths}, they lie below
$b-a+2$ and $b'-a+2=\crl(y)+3$, respectively.
Applying Lemma~\ref{lem:low-fillings} in degrees $i$ and zero
with the constant in \eqref{eq:low-filling-constant}, we
obtain chains $c$ and $c'$ satisfying
\[
 \begin{aligned}
  \partial c&=\operatorname{cut}^{L}(z),&
   \operatorname{supp}c&\subseteq\Lambda_{\cL}^{<b-a+2+C'_{\F}(U)}M,\\
  \partial c'&=\operatorname{cut}^{R}(z')-1,&
   \operatorname{supp}c'&\subseteq\Lambda_{\cL}^{<\crl(y)+3+C'_{\F}(U)}M.
 \end{aligned}
\]
If $b-a+2\le0$, then $\operatorname{cut}^{L}(z)=0$ and
we simply take $c=0$.

Since $\deg z'$ is even, \eqref{eq:cut-boundary} gives
\[
 \partial\bigl(H(z,z')+z'*c-c'*z\bigr)=1*z.
\]
By the second line of \eqref{eq:cut-lengths}, $H(z,z')$ lies
below $b+\crl(y)+3$. Both $z'*c$ and $c'*z$ lie below
\[
 b'+(b-a+2+C'_{\F}(U))=b+C'_{\F}(U)+\crl(y)+3.
\]
Shrinking the initial constant segment of $1*z$ gives a
length-preserving prism with boundary $z-1*z$. Adding this prism
to $H(z,z')+z'*c-c'*z$ gives a filling of $z$ below
$b+C'_{\F}(U)+\crl(y)+3$.

Since $C'_{\F}(U)$ suffices for $0\le j<D$, we obtain
\eqref{eq:fill-kernel} in every degree with
\[
 C_{\F}(U)=C'_{\F}(U)+\crl(y)+3. \qedhere
\]
\end{proof}

\subsection{Passage to the free loop space}\label{sec:passage-free}

\begin{proof}[Proof of Proposition~\ref*{x:l:depth}]
For $U=\Omega_o M$, Lemmas~\ref{lem:based-fillings}
and~\ref{lem:based-resonance} give \eqref{eq:fill-kernel} and
\eqref{eq:birth-window}, respectively. We extend both estimates
to $\Lambda M$ using the cover of $M$ chosen in
Section~\ref{sec:based-filling}.

For each nonempty intersection $B_J$, put
$U_J\coloneqq\{\eta\in\Lambda M\mid\eta(0)\in B_J\}$.
Using the paths in \eqref{eq:auxiliary-paths}, we define maps
$U_J\to U$ and $U\to U_J$ by
\[
 \eta\longmapsto\sigma_{J,x}*\eta*\sigma_{J,x}^{-1}
       \quad(x=\eta(0)),\qquad
       \omega\longmapsto\sigma_J^{-1}*\omega*\sigma_J.
\]
These maps are homotopy inverses. In the composite on $U$,
we contract the two copies of $\sigma_J*\sigma_J^{-1}$. In the
composite on $U_J$, contracting the two copies of
$\sigma_J^{-1}*\sigma_J$ leaves the loop
$[x_J,x]_g*\eta*[x,x_J]_g$ up to reparametrization.
Moving the basepoint from $x_J$ to $x$ along $[x_J,x]_g$
shortens both geodesic segments and gives a homotopy to $\eta$.
Only the auxiliary paths are reversed. Since their $g$-lengths
are uniformly bounded and $F\le|\cdot|_g$, both maps and both
homotopies increase $\cL$ by at most
a constant $K_J\ge0$ independent of the level and the degree.

Let $z$ be a $j$-cycle in $U_J$ that lies below $b$ and
bounds in $U_J$. Its image under $U_J\to U$ lies below
$b+K_J$ and represents zero in $H_j(U)$. By
\eqref{eq:fill-kernel}, we can fill this image in $U$ by a
chain that lies below $b+K_J+C_{\F}(U)$.
We map this chain back to $U_J$ by the homotopy inverse and add
the prism of $z$ under the homotopy from the composite
$U_J\to U\to U_J$ to the identity. The resulting chain has
boundary $z$ and lies below $b+C_{\F}(U)+2K_J$.
This gives \eqref{eq:fill-kernel} with
$C_{\F}(U_J)=C_{\F}(U)+2K_J$.

If $b+K_J<s_{\F}j-e_{\F}(U)$, then by \eqref{eq:birth-window}
the map $U_J\to U$ sends every $j$-cycle in $U_J$ that lies
below $b$ to a boundary in $U$. Since the map induces an
isomorphism on homology, each such cycle bounds in $U_J$.
If $b-K_J>s_{\F}j+e_{\F}(U)$, every class in $H_j(U)$ has a
representative below $b-K_J$ by \eqref{eq:birth-window}.
Mapping these cycles back by the homotopy inverse gives a
representative below $b$ for each class in $H_j(U_J)$.
Hence \eqref{eq:birth-window} holds with
the same slope $s_{\F}$ and
$e_{\F}(U_J)=e_{\F}(U)+K_J$.

We now argue by induction on the number of sets in a
finite union of the $U_J$. For a union of $k\ge2$ sets, the
induction hypothesis gives \eqref{eq:fill-kernel} and
\eqref{eq:birth-window} on the last set $U_K$ and on the
union of the first $k-1$ sets. It also applies to the
intersection of these two open sets, which is a union of at
most $k-1$ sets of the same form since $U_J\cap U_K=U_{J\cup K}$
whenever the intersection is nonempty. The slope in
\eqref{eq:birth-window} is $s_{\F}$ in all three cases.
Wang's Mayer--Vietoris argument in
\cite[proof of Lemma~3.8]{W} extends both estimates to the
union of all $k$ sets (see also \cite[Section~8]{CDZ}).
The argument applies to $\cL$ since neither barycentric
subdivision nor the associated chain homotopy enlarges supports.
In particular, the estimates hold on
$\Lambda M=\bigcup_{i=0}^N U_{\{i\}}$.

Evaluation at zero induces a chain retraction onto $C_*(M;\F)$
at every positive level and on the full loop space.
Its kernel is naturally isomorphic to the relative chain complex.
Thus relative homology is a direct summand of absolute
homology, and the splitting commutes with the maps induced by
inclusion. It follows that \eqref{eq:fill-kernel} and
\eqref{eq:birth-window} hold for $(\Lambda M,M)$ with the same
constants.
By Lemma~\ref{lem:length-comparison}, the inclusions
$(\Lambda_{\cR}^{<b}M,M)\hookrightarrow(\Lambda_{\cL}^{<b}M,M)$
induce isomorphisms on homology that are natural in $b$.
We may therefore replace $\cL$ by $\cR$ in both estimates.

Set $C_{\F}=C_{\F}(\Lambda M)$ and
$e_{\F}=e_{\F}(\Lambda M)$.
Suppose that a finite bar $(a,d]$ has length $d-a>C_{\F}$.
Choose $b$ with $a<b<d-C_{\F}$.
By the interval decomposition in Section~\ref{sec:barcode-counts},
this bar gives a class at level $b$
that vanishes in $H_*(\Lambda M,M;\F)$ but survives at level
$b+C_{\F}$. This contradicts \eqref{eq:fill-kernel} and proves
\textup{(\ref{it:depth-finite})}.

The summand of $H_j(\Lambda M,M;\F)$ corresponding to an
infinite bar $(a,\infty)$ lies in $\im(\iota_b)_*$
precisely when $b>a$.
In degree $j$, \eqref{eq:birth-window} shows that
$(\iota_b)_*$ is zero for $b<s_{\F}j-e_{\F}$ and surjective for $b>s_{\F}j+e_{\F}$.
Hence $s_{\F}j-e_{\F}\le a\le s_{\F}j+e_{\F}$, proving
\textup{(\ref{it:depth-infinite})}.
\end{proof}

\section{A Smith inequality for finite bars}\label{sec:smith}
Let $M$ be a closed simply connected manifold
of real dimension $n\ge3$ satisfying \eqref{intro:params}. In Section~\ref{sec:smith-pairs}
we prove a Smith inequality with a correction term for any
Finsler metric $F$ on $M$, including irreversible metrics.
In Section~\ref{sec:decomposition}, under the additional
assumptions that $F$ is bumpy and $\cN(M,F)<\infty$, we use the
local BV operator to count the finite bars ending at certain
critical lengths.
We then derive a formula for the correction term.

\subsection{A Smith inequality with a correction term}\label{sec:smith-pairs}

Fix a prime $p$ and let $a$ be a positive regular value of $\cR$.
Recall from Section~\ref{sec:barcode-counts} that $T_q(a)$ and
$P_q(a)$ count the finite and infinite bars of degree $q$
containing $a$, respectively. By Section~\ref{sec:loopcomparison},
the sum
\[
 T_{\overline{n-1}}(a)=\sum_{q\equiv n-1\pmod 2}T_q(a)
\]
is finite.
The value $a/p$ is regular as well, since the $p$th iterate
of a closed geodesic of length $a/p$ would have length $a$.

In Proposition~\ref{thm:smith} we prove a refinement of the Smith
inequality $T_{\overline{n-1}}(a)\ge T_{\overline{n-1}}(a/p)$.
The proof uses the surjectivity of the forgetful map of
Section~\ref{sec:local-homology} for the pair $(\Lambda M,M)$
in degrees $q\equiv n-1\pmod 2$.

\begin{lemma}\label{lem:lift}
For every sufficiently large prime $p$, the forgetful map
\[
 \pi^*\colon H^q_{\TT}(\Lambda M,M;\F)\longrightarrow H^q(\Lambda M,M;\F)
\]
is surjective for every $q\equiv n-1\pmod 2$.
If $M=S^n$, this holds for every prime $p$.
\end{lemma}
\begin{proof}
Suppose first that $M$ is not diffeomorphic to $S^n$.
Then $n\ge4$ by the three-dimensional Poincar\'e theorem. The pair
$(\Lambda M,M)$ and the circle action are independent of the metric,
so we may choose any Riemannian metric on $M$. Since $n=dh$ and
$h=1$ when $d$ is odd, we have $d-1\equiv n-1\pmod 2$. In view of \eqref{intro:params}, the first
assertion of \cite[Proposition~3.1]{CDZ} gives the desired
surjectivity for all sufficiently large primes $p$.

For $M=S^n$, we use the Gysin argument of \cite[Section~5]{CDZ}
with integral coefficients. Let $j\equiv n\pmod 2$. By
\eqref{loop:ord-rel} and \cite[Section~3.3]{Zil} (see also
\cite[Theorems~16 and~17]{Men}), torsion in $H_*(\Lambda M,M;\Z)$
occurs only for even $n$ and then only in degrees $2k(n-1)$,
$k\ge1$. Thus $H_{j-1}(\Lambda M,M;\Z)$ is free abelian, and the
universal coefficient theorem gives an injection
\[
 H^j(\Lambda M,M;\Z)\hookrightarrow H^j(\Lambda M,M;\Q).
\]

For $j\le n$, $H^j(\Lambda M,M;\Q)=0$ by
Section~\ref{sec:reference}. For $j>n$, we have $j-1>n$ by parity,
so $\Delta$ is injective on $H^j(\Lambda M,M;\Q)$ by
\cite[Proposition~5.2(ii)]{W}. By naturality under change of
coefficients, $\Delta$ is injective over $\Z$ as well. Hence
$\pi_!$ is injective by \eqref{eq:bv-gysin}. The Gysin sequence gives
\[
 H^j_{\TT}(\Lambda M,M;\Z)=uH^{j-2}_{\TT}(\Lambda M,M;\Z).
\]
Induction from negative degrees now yields
$H^j_{\TT}(\Lambda M,M;\Z)=0$ for all $j\equiv n\pmod 2$.

Let $q\equiv n-1\pmod 2$. Since
$H^{q-1}_{\TT}(\Lambda M,M;\Z)=0$, the Gysin sequence gives
surjectivity of $\pi^*$ in degree $q$ over $\Z$.
Since $q+1\equiv n\pmod 2$, $H^{q+1}(\Lambda M,M;\Z)$ embeds in
$H^{q+1}(\Lambda M,M;\Q)$ and is therefore torsion-free.
Thus, by the coefficient sequence
$0\to\Z\xrightarrow{p}\Z\to\F\to0$, every class in
$H^q(\Lambda M,M;\F)$ lifts to an integral class. Lifting this class
equivariantly and reducing modulo $p$ proves the assertion for
every prime $p$.
\end{proof}

Recall that $H^*(B\TT;\F)=\F[u]$ with $|u|=2$.
For a graded vector space $V^*=\bigoplus_i V^i$, write
$V^{\bar q}\mathrel{\coloneqq}\bigoplus_{i\equiv q\pmod 2}V^i$.
Let $\mathcal P^q(a)$ be the image of the restriction
\[
 \iota_a^*\colon H^q(\Lambda M,M;\F)
 \longrightarrow H^q(\Lambda_{\cR}^{<a}M,M;\F).
\]
We denote the image of the corresponding restriction in
$\TT$-equivariant cohomology by $\mathcal P_{\TT}^q(a)$.
By duality over $\F$,
\[
 \dim_{\F}\mathcal P^q(a)=P_q(a),\qquad
 T_q(a)=\dim_{\F}H^q(\Lambda_{\cR}^{<a}M,M;\F)
             -\dim_{\F}\mathcal P^q(a).
\]
Lemma~\ref{lem:lift} concerns the full loop space.
To measure the failure of surjectivity of the forgetful map
on a sublevel, we put
\begin{equation}\label{eq:dual}
 \nu_q(a)\mathrel{\coloneqq}\dim_{\F}\coker\bigl(\pi^*\colon
 H^q_{\TT}(\Lambda_{\cR}^{<a}M,M;\F)
 \to H^q(\Lambda_{\cR}^{<a}M,M;\F)\bigr).
\end{equation}
We also set
$\nu_{\overline{n-1}}(a)\mathrel{\coloneqq}\sum_{q\equiv n-1\pmod 2}\nu_q(a)$.

By the Gysin sequence, $\pi_!$ identifies the cokernel in
\eqref{eq:dual} with the kernel of multiplication by $u$ in
degree $q-1$. Thus
\[
 \nu_q(a)=\dim_{\F}\ker\bigl(u\colon
 H^{q-1}_{\TT}(\Lambda_{\cR}^{<a}M,M;\F)\longrightarrow
 H^{q+1}_{\TT}(\Lambda_{\cR}^{<a}M,M;\F)\bigr).
\]

For Riemannian metrics in dimensions $n\ge4$ and odd primes $p$,
Chen, Deng and Zhang \cite[Proposition~2.2]{CDZ} proved
\eqref{eq:refined} under the assumption that the forgetful map
in Lemma~\ref{lem:lift} is surjective.
Their rank comparison does not require the assumption in
\cite[Section~2.4]{CDZ} that the prime closed geodesics have only
finitely many distinct images in $M$. Replacing $a$ by $a/p$
in \cite[(2.6)--(2.7)]{CDZ}, we see that the correction term
in their inequality is precisely $\nu_{\overline{n-1}}(a)$.
For a doubling inequality in reflection-equivariant cohomology
over $\mathbb F_2$ on Riemannian spheres, see
\cite[Theorem~10.2]{OpenAI}.

\begin{proposition}\label{thm:smith}
Let $p$ be a sufficiently large prime. If $M=S^n$, $p$ may be
any prime. For every positive
regular value $a$ of $\cR$, we have
\begin{equation}\label{eq:refined}
 T_{\overline{n-1}}(a)\ge T_{\overline{n-1}}(a/p)+\nu_{\overline{n-1}}(a).
\end{equation}
In particular, if $T_{\overline{n-1}}(a)=T_{\overline{n-1}}(a/p)$,
then $\nu_{\overline{n-1}}(a)=0$.
\end{proposition}
\begin{proof}
As in the proof of \cite[Proposition~2.2]{CDZ}, we compare
the ranks over $\F[u]$ of
$H_{\TT}^{\overline{n-1}}(\Lambda_{\cR}^{<a}M,M;\F)$ and its
submodule $\mathcal P_{\TT}^{\overline{n-1}}(a)$.

\smallskip
\noindent\emph{Step~1. Lifting a homogeneous basis.}\enspace
Consider the forgetful map
\[
 \pi^*\colon H^{\overline{n-1}}_{\TT}(\Lambda_{\cR}^{<a}M,M;\F)
 \longrightarrow H^{\overline{n-1}}(\Lambda_{\cR}^{<a}M,M;\F).
\]
The image of $\pi^*$ is finite-dimensional by
Section~\ref{sec:loopcomparison}.
Since the forgetful map commutes with restriction to the
sublevel, Lemma~\ref{lem:lift} gives
\[
 \pi^*\mathcal P_{\TT}^{\overline{n-1}}(a)=\mathcal P^{\overline{n-1}}(a).
\]
Choose a homogeneous $\F$-basis of $\mathcal P^{\overline{n-1}}(a)$
and extend it to a homogeneous basis of $\im\pi^*$.
Lift the basis of $\mathcal P^{\overline{n-1}}(a)$ to
$\mathcal P_{\TT}^{\overline{n-1}}(a)$ and the remaining basis
vectors to $H_{\TT}^{\overline{n-1}}(\Lambda_{\cR}^{<a}M,M;\F)$,
preserving degrees. For $q\equiv n-1\pmod 2$ and
$x\in H^q_{\TT}(\Lambda_{\cR}^{<a}M,M;\F)$, write $\pi^*x$ as a
linear combination of the basis vectors of degree $q$.
By the Gysin sequence, subtracting the same linear combination
of their lifts from $x$ leaves an element of
$uH^{q-2}_{\TT}(\Lambda_{\cR}^{<a}M,M;\F)$.
Since cohomology vanishes in negative degrees, induction on $q$
shows that the lifts generate
$H_{\TT}^{\overline{n-1}}(\Lambda_{\cR}^{<a}M,M;\F)$ over $\F[u]$.

Over the field of fractions $\F(u)$,
the lifts of the basis of $\mathcal P^{\overline{n-1}}(a)$
span a subspace of dimension at most
$\rk_{\F[u]}\mathcal P_{\TT}^{\overline{n-1}}(a)$.
Each additional lift increases the dimension by at most one.
We thus obtain
\[
 \begin{aligned}
 T_{\overline{n-1}}(a)-\nu_{\overline{n-1}}(a)
 &{}=\dim_{\F}\im\pi^*-\dim_{\F}\mathcal P^{\overline{n-1}}(a)\\
 &\ge \rk_{\F[u]} H_{\TT}^{\overline{n-1}}(\Lambda_{\cR}^{<a}M,M;\F)
      -\rk_{\F[u]}\mathcal P_{\TT}^{\overline{n-1}}(a).
 \end{aligned}
\]
The equality follows from duality over $\F$ and \eqref{eq:dual}.

\smallskip
\noindent\emph{Step~2. Localization at the $\Z_p$-fixed point set.}\enspace
We claim that
\[
 H^q_{\TT}\bigl(\Lambda_{\cR}^{<a}M,(\Lambda_{\cR}^{<a}M)^{\Z_p};\F\bigr)=0
 \qquad(q\gg1).
\]
To use the approximation by broken geodesics, we first
restrict the action to the subgroup $\Z_p\subset\TT$ of order $p$.
Take $E\Z_p=E\TT$. For any $\TT$-pair $(X,A)$, the projection
$(X_{\Z_p},A_{\Z_p})\to(X_{\TT},A_{\TT})$ is obtained from the
circle bundle $\pi$ in Section~\ref{sec:local-homology} by taking
the quotient of each fiber by $\Z_p$. Since $\TT\to\TT/\Z_p$ has degree $p$, the Euler
class of this bundle is $pu=0$ over $\F$ (see \cite[Section~2.2]{CDZ}).
By the Gysin sequence, the restriction
$H^*_{\TT}(X,A;\F)\to H^*_{\Z_p}(X,A;\F)$ is injective.
It therefore suffices to prove that the $\Z_p$-equivariant
cohomology of the pair
$(\Lambda_{\cR}^{<a}M,(\Lambda_{\cR}^{<a}M)^{\Z_p})$
vanishes in high degrees.

Choose a sufficiently large multiple $k$ of $p$.
The $\Z_k$-equivariant deformation in
Section~\ref{sec:loopcomparison} gives a $\Z_p$-equivariant
deformation retraction of the pair
$(\Lambda_{\cR}^{<a}M,(\Lambda_{\cR}^{<a}M)^{\Z_p})$
onto $(\Lambda(k,a),\Lambda(k,a)^{\Z_p})$.
Translation by $1/p$ permutes the $k$ subintervals without
reversing their orientation. Thus the deformation also applies
when $F$ is irreversible.

In the vertex coordinates
of Section~\ref{sec:loopcomparison}, $\Z_p$ acts by cyclic
permutations on an open subset of $M^k$. The fixed point set
$\Lambda(k,a)^{\Z_p}$ is therefore a closed submanifold of
$\Lambda(k,a)$.

Choose an open $\Z_p$-equivariant tubular neighborhood of
$\Lambda(k,a)^{\Z_p}$ in $\Lambda(k,a)$.
Radial contraction in the normal fibers gives a $\Z_p$-equivariant
deformation retraction of the neighborhood onto the fixed point set.
In computing relative
$\Z_p$-equivariant cohomology, we may therefore replace
$\Lambda(k,a)^{\Z_p}$ by the neighborhood and then excise the
fixed point set. Since $p$ is prime, $\Z_p$ acts freely on
$\Lambda(k,a)\setminus\Lambda(k,a)^{\Z_p}$.
The relative Borel cohomology after excision is thus the
ordinary cohomology of a pair of finite-dimensional quotient
manifolds and vanishes in high degrees.

By injectivity of restriction from $\TT$ to $\Z_p$,
$H^*_{\TT}(\Lambda_{\cR}^{<a}M,(\Lambda_{\cR}^{<a}M)^{\Z_p};\F)$
vanishes in high degrees. Since $\deg u=2$, a power of $u$
annihilates this module. The exact sequence of the triple
$M\subset(\Lambda_{\cR}^{<a}M)^{\Z_p}\subset\Lambda_{\cR}^{<a}M$
now gives the restriction isomorphism
\[
 H^*_{\TT}(\Lambda_{\cR}^{<a}M,M;\F)[u^{-1}]
 \xrightarrow{\ \cong\ }
 H^*_{\TT}\bigl((\Lambda_{\cR}^{<a}M)^{\Z_p},M;\F\bigr)[u^{-1}].
\]

\smallskip
\noindent\emph{Step~3. Iteration and the change of circle action.}\enspace
For an $\TT$-space $X$, let $X^{(p)}$ denote $X$ with
the action $(s,x)\mapsto(ps)\cdot x$. The iteration map
$\psi_p\colon(\Lambda M)^{(p)}\to\Lambda M$ defined by
$\psi_p(\eta)=\eta^p$ satisfies
\[
 \rho(s,\eta^p)=\rho(ps,\eta)^p,\qquad
 \cR(\eta^p)=p\cR(\eta).
\]
The second identity uses only positive homogeneity of $F$.
As in the proof of \cite[Lemma~4.12]{W}, iteration induces
an $\TT$-equivariant homeomorphism
\[
 \bigl((\Lambda_{\cR}^{<a/p}M)^{(p)},M\bigr)
 \mathrel{\xrightarrow{\ \psi_p\ }}\bigl((\Lambda_{\cR}^{<a}M)^{\Z_p},M\bigr).
\]

By \cite[Theorem~6.2 and Lemma~6.4]{OB}, for every
prime $p$ and every $\TT$-space $X$ there is
a natural isomorphism of graded $\F[u]$-modules
\[
 H^*_{\TT}(X^{(p)};\F)\cong H^*(X;\F)\otimes_{\F}\F[u].
\]

For $X=\Lambda M$ or $X=\Lambda_{\cR}^{<b}M$, $b>0$,
the ordinary restriction $H^*(X;\F)\to H^*(M;\F)$ is
surjective since evaluation at zero is a retraction.
By naturality of the preceding isomorphism, the equivariant
restriction for the modified action corresponds to the ordinary
restriction tensored with the identity on $\F[u]$. Hence the
equivariant restriction is also surjective. Taking kernels and using the long exact
sequences in ordinary and $\TT$-equivariant cohomology,
we obtain a natural isomorphism
\[
 \Phi_X\colon H^*_{\TT}(X^{(p)},M;\F)
 \xrightarrow{\ \cong\ } H^*(X,M;\F)\otimes_{\F}\F[u].
\]

\smallskip
\noindent\emph{Step~4. Comparison of ranks.}\enspace
Since iteration commutes with the sublevel inclusions,
naturality of $\Phi_X$ gives the commutative diagram
\[
 \begin{array}{@{}ccc@{}}
 H^*_{\TT}(\Lambda M,M;\F)
 &\xrightarrow{\ \Phi_{\Lambda M}\circ\psi_p^*\ }&
 H^*(\Lambda M,M;\F)\otimes_{\F}\F[u]\\
 \big\downarrow && \big\downarrow\\
 H^*_{\TT}(\Lambda_{\cR}^{<a}M,M;\F)
 &\xrightarrow{\ \Phi_{\Lambda_{\cR}^{<a/p}M}\circ\psi_p^*\ }&
 H^*(\Lambda_{\cR}^{<a/p}M,M;\F)\otimes_{\F}\F[u].
 \end{array}
\]
The left vertical arrow is the equivariant restriction
induced by $\iota_a$, and the right vertical arrow is
$\iota_{a/p}^*\otimes\operatorname{id}_{\F[u]}$. In the bottom row,
$\psi_p^*$ is restriction to the fixed point set followed by
pullback under the homeomorphism in Step~3.
By Steps~2 and~3, the bottom arrow induces an isomorphism
\begin{equation}\label{eq:local}
 H^*_{\TT}(\Lambda_{\cR}^{<a}M,M;\F)[u^{-1}]
 \cong H^*(\Lambda_{\cR}^{<a/p}M,M;\F)\otimes_{\F}\F[u,u^{-1}].
\end{equation}

We do not need the top horizontal map to become an
isomorphism after inverting $u$.
Since $u$ has degree two, we may restrict to the degrees
congruent to $n-1$ modulo two.
By commutativity, \eqref{eq:local} sends
$\mathcal P_{\TT}^{\overline{n-1}}(a)[u^{-1}]$
into $\mathcal P^{\overline{n-1}}(a/p)\otimes_{\F}\F[u,u^{-1}]$.
Since localization preserves rank, we obtain
\[
 \begin{aligned}
 \rk_{\F[u]} H_{\TT}^{\overline{n-1}}(\Lambda_{\cR}^{<a}M,M;\F)
   &=\dim_{\F}H^{\overline{n-1}}(\Lambda_{\cR}^{<a/p}M,M;\F),\\
 \rk_{\F[u]}\mathcal P_{\TT}^{\overline{n-1}}(a)
   &\le\dim_{\F}\mathcal P^{\overline{n-1}}(a/p).
 \end{aligned}
\]
Substituting these two estimates into the inequality in
Step~1 gives \eqref{eq:refined}.
\end{proof}

\subsection{Right endpoints of finite bars and the correction term}\label{sec:decomposition}

Throughout this subsection we assume that $F$ is bumpy and
$\cN(M,F)<\infty$. Fix a sufficiently large odd prime $p$.

We call a critical length $a$ \emph{admissible for $p$} if $p\nmid m$
for every prime closed geodesic $c$ and every $m\ge1$ with
$\cL(c^m)=a$.
Recall from Section~\ref{sec:barcode-counts} that
$\mathfrak t_{q+1}^-(a)$ counts the finite bars of degree $q$
ending at $a$, and $\mathfrak m_{q+1}(a)$ counts the good
iterates of length $a$ and index $q+1$.

\begin{proposition}\label{local}
Let $a$ be a critical length admissible for $p$, and let
$a_-$ and $a_+$ be positive regular values of $\cR$ such that
$a_-<a<a_+$ and $(a_-,a_+)$ contains no other critical length.
If $\nu_{\overline{n-1}}(a_-)=\nu_{\overline{n-1}}(a_+)=0$, then
\begin{equation}\label{bd}
 \mathfrak t_{q+1}^-(a)=\mathfrak m_{q+1}(a)\qquad(q\equiv n-1\pmod 2).
\end{equation}
\end{proposition}
\begin{proof}
For $j\in\Z$, put
\[
 V^j\coloneqq H^j(\Lambda_{\cR}^{<a_+}M,\Lambda_{\cR}^{<a_-}M;\F).
\]
The triple
$M\subset\Lambda_{\cR}^{<a_-}M\subset\Lambda_{\cR}^{<a_+}M$
gives the exact sequence
\[
 H^q(\Lambda_{\cR}^{<a_+}M,M;\F)
 \longrightarrow H^q(\Lambda_{\cR}^{<a_-}M,M;\F)
 \xrightarrow{\partial_q}V^{q+1}
 \xrightarrow{\jmath^*}H^{q+1}(\Lambda_{\cR}^{<a_+}M,M;\F),
\]
where $\jmath^*$ is induced by the inclusion of pairs
$(\Lambda_{\cR}^{<a_+}M,M)\hookrightarrow
(\Lambda_{\cR}^{<a_+}M,\Lambda_{\cR}^{<a_-}M)$.
We take all groups in negative degrees to be zero and
put $\partial_q=0$ for $q<0$.

By \eqref{local:split} and Lemma~\ref{lem:local-circle},
only good iterates contribute to $V^*$. Each such iterate
$c^m$ of index $j$ contributes one generator in degree $j$
and one in degree $j+1$. On the summand corresponding to
$c^m$, Lemma~\ref{lem:local-bv} allows us to choose the two
generators so that $\Delta$ maps the generator in degree $j+1$
to $m$ times the generator in degree $j$. Since $p\nmid m$, we have
\[
 \ker(\Delta|_{V^j})=
 \Delta V^{j+1},
 \qquad \dim_{\F}\ker(\Delta|_{V^j})=\mathfrak m_j(a).
\]

Fix $q\equiv n-1\pmod 2$.
By duality and exactness,
\[
 \dim_{\F}\im\partial_q
 =\dim_{\F}\ker\bigl[H_q(\Lambda_{\cR}^{<a_-}M,M;\F)
 \longrightarrow H_q(\Lambda_{\cR}^{<a_+}M,M;\F)\bigr]
 =\mathfrak t_{q+1}^-(a).
\]
The last equality follows from the interval decomposition in
Section~\ref{sec:barcode-counts}, since $a$ is the only critical
length in $(a_-,a_+)$.

For $q\ge0$, we prove $\im\partial_q=\Delta V^{q+2}$
as in the last paragraph of the proof of
\cite[Proposition~4.13]{W}.
The only symmetry needed here is invariance of $\cR$ under
rotation of loops, which holds even when $F$ is irreversible.
Since $\nu_{\overline{n-1}}(a_-)=\nu_{\overline{n-1}}(a_+)=0$, all classes in
$H^q(\Lambda_{\cR}^{<a_-}M,M;\F)$ and
$H^{q+2}(\Lambda_{\cR}^{<a_+}M,M;\F)$ lift equivariantly
by \eqref{eq:dual}.
The Gysin sequence gives $\pi_!\pi^*=0$, so
\eqref{eq:bv-gysin} implies that $\Delta$ vanishes on both groups.
Naturality and the boundary formula
for the slant product give $\jmath^*\Delta=\Delta\jmath^*$
and $\Delta\partial_q=\pm\partial_{q-1}\Delta$.
Hence $\jmath^*\Delta V^{q+2}=0$ and $\Delta\partial_q=0$,
which gives
\[
 \Delta V^{q+2}\subset\ker\jmath^*=\im\partial_q
 \subset\ker(\Delta|_{V^{q+1}})=\Delta V^{q+2}.
\]
Thus $\mathfrak t_{q+1}^-(a)=\dim_{\F}\Delta V^{q+2}=\mathfrak m_{q+1}(a)$.

For even $n$, it remains to prove \eqref{bd} for $q=-1$. Since
$\nu_1(a_+)=0$, the Gysin sequence and \eqref{eq:bv-gysin} give
$\Delta H^1(\Lambda_{\cR}^{<a_+}M,M;\F)=0$. Hence
\[
 \Delta V^1\subset\ker\jmath^*=\im\partial_{-1}=0.
\]
It follows that $\mathfrak m_0(a)=\dim_{\F}\Delta V^1
=0=\mathfrak t_0^-(a)$.
\end{proof}

To apply Proposition~\ref{local}, we need to know when
$\nu_{\overline{n-1}}$ vanishes on both sides of a critical length.
For each positive regular value $a$ of $\cR$, put
\[
 W_q(a)\mathrel{\coloneqq}M_q(a)-T_q^-(a),\qquad
 W_{\bar n}(a)\mathrel{\coloneqq}\sum_{q\equiv n\pmod 2}W_q(a).
\]
$M_q(a)$ counts the good iterates of index $q$ and length less
than $a$, and $T_q^-(a)$ counts the finite bars of degree $q-1$
ending strictly below $a$.
Neither count is restricted to critical lengths admissible
for $p$. If $n$ is even, the sum
includes $W_0(a)=M_0(a)$ since $T_0^-(a)=0$.

In Section~\ref{sec:forward} we shall use
Proposition~\ref{thm:smith} to deduce $\nu_{\overline{n-1}}(a)=0$
from $T_{\overline{n-1}}(a)=T_{\overline{n-1}}(a/p)$.
In Section~\ref{sec:ratios} we shall use Lemma~\ref{sp:rec}
to deduce $\nu_{\overline{n-1}}(a)=0$ from
$W_{\bar n}(a)=W_{\bar n}(a/p)$.

\begin{lemma}\label{sp:rec}
For every positive regular value $a$ we have
\begin{equation}\label{sp:steps}
 0\le W_{\bar n}(a)-W_{\bar n}(a/p)=\nu_{\overline{n-1}}(a)\le T_{\overline{n-1}}(a)-T_{\overline{n-1}}(a/p).
\end{equation}
In particular, $0\le W_{\bar n}(a)\le T_{\overline{n-1}}(a)$.
\end{lemma}
\begin{proof}
Fix a positive regular value $a$ of $\cR$. Recall from
Section~\ref{sec:smith-pairs} that $a/p$ is also regular.
To compute $\nu_{\overline{n-1}}(a)$, we compare
$\Lambda_{\cR}^{<a}M$ with its $\Z_p$-fixed point set as in
the proof of \cite[Lemma~4.12]{W}. For $q\ge0$, put
\[
 d_q\mathrel{\coloneqq}\dim_{\F}H^q_{\TT}(\Lambda_{\cR}^{<a}M,M;\F)
 -\dim_{\F}H^q_{\TT}\bigl((\Lambda_{\cR}^{<a}M)^{\Z_p},M;\F\bigr).
\]
For $q<0$, set $d_q=0$ and $\nu_q(a)=0$.
By Step~3 of the proof of Proposition~\ref{thm:smith},
$\psi_p$ is an $\TT$-equivariant homeomorphism from
$(\Lambda_{\cR}^{<a/p}M)^{(p)}$ onto
$(\Lambda_{\cR}^{<a}M)^{\Z_p}$.
By Section~\ref{sec:loopcomparison}, $H_q(\Lambda_{\cR}^{<b}M,M;\Z)$
is finitely generated for $b\in\{a,a/p\}$. Since $B\TT$ is simply
connected and of finite type, the Serre spectral sequence in homology
shows that the two Borel pairs defining $d_q$ have finitely generated
integral homology in each degree.

By Step~2 of the proof of Proposition~\ref{thm:smith},
\[
 H^q_{\TT}\bigl(\Lambda_{\cR}^{<a}M,
 (\Lambda_{\cR}^{<a}M)^{\Z_p};\F\bigr)=0\qquad(q\gg1).
\]
For $q\gg1$, restriction to the fixed point set is therefore an
isomorphism in $\TT$-equivariant cohomology relative to $M$ over
$\F$, so $d_q=0$.

\smallskip
\noindent\emph{Step~1. The Gysin sequence.}\enspace
We claim that for every $q\ge0$,
\begin{equation}\label{sp:alt}
 d_q-d_{q-1}
 =M_q(a)-M_q(a/p)-T_{q+1}^-(a)+T_{q+1}^-(a/p)-\nu_q(a).
\end{equation}
Taking dimensions in the Gysin sequence for
$(\Lambda_{\cR}^{<a}M,M)$ and using \eqref{eq:dual}, we obtain
\[
 \begin{aligned}
 &\dim_{\F}H^q_{\TT}(\Lambda_{\cR}^{<a}M,M;\F)
 -\dim_{\F}H^{q-2}_{\TT}(\Lambda_{\cR}^{<a}M,M;\F)\\
 &\qquad=\dim_{\F}H^q(\Lambda_{\cR}^{<a}M,M;\F)
 -\nu_q(a)-\nu_{q-1}(a).
 \end{aligned}
\]
For the fixed point set, Step~3 of the proof of
Proposition~\ref{thm:smith} gives
\[
 H^*_{\TT}\bigl((\Lambda_{\cR}^{<a}M)^{\Z_p},M;\F\bigr)
 \cong H^*(\Lambda_{\cR}^{<a/p}M,M;\F)\otimes_{\F}\F[u].
\]
Since $\deg u=2$, only the summand
$H^q(\Lambda_{\cR}^{<a/p}M,M;\F)\otimes 1$ contributes to the
difference between the dimensions of the tensor product in
degrees $q$ and $q-2$.
By the definition of $d_q$ and duality over $\F$,
\[
 d_q-d_{q-2}
 =\dim_{\F}H_q(\Lambda_{\cR}^{<a}M,M;\F)
 -\dim_{\F}H_q(\Lambda_{\cR}^{<a/p}M,M;\F)
 -\nu_q(a)-\nu_{q-1}(a).
\]
Apply \eqref{eq:filtered-count} at the levels $a$ and $a/p$.
For $q=0$ we obtain \eqref{sp:alt} since
$M_{-1}(b)=T_0^-(b)=0$ for $b\in\{a,a/p\}$.
For $q\ge1$ we obtain the sum of \eqref{sp:alt} in degrees $q$
and $q-1$. Subtracting \eqref{sp:alt} in degree $q-1$ gives
the induction step.

\smallskip
\noindent\emph{Step~2. The Euler characteristic.}\enspace
To sum \eqref{sp:alt} over $q\equiv n-1\pmod 2$, we first
compute $\sum_{q\ge0}(-1)^q d_q$. Consider the triple of Borel
constructions (see Section~\ref{sec:local-homology})
\[
 M_{\TT}\subset\bigl((\Lambda_{\cR}^{<a}M)^{\Z_p}\bigr)_{\TT}
 \subset(\Lambda_{\cR}^{<a}M)_{\TT}.
\]
In sufficiently high degrees, restriction to the fixed point set
induces an isomorphism in $\TT$-equivariant cohomology relative to $M$ over $\F$.
We truncate the long exact cohomology sequence of the triple
just after the restriction map in one such degree. Taking the
alternating sum of dimensions gives
\[
 \sum_{q\ge0}(-1)^q d_q
 =\sum_{q\ge0}(-1)^q\dim_{\F}
 H^q_{\TT}\bigl(\Lambda_{\cR}^{<a}M,(\Lambda_{\cR}^{<a}M)^{\Z_p};\F\bigr).
\]

By the homology sequence of the triple, the pair
$\bigl((\Lambda_{\cR}^{<a}M)_{\TT},
((\Lambda_{\cR}^{<a}M)^{\Z_p})_{\TT}\bigr)$
has finitely generated integral homology in every degree.
Applying the universal coefficient theorem for homology
\cite[Corollary~3A.4 and Proposition~3A.5]{Hatcher} and then
dualizing over $\F$ and $\Q$, we obtain
\[
 \begin{gathered}
 \dim_{\F}H^q_{\TT}\bigl(\Lambda_{\cR}^{<a}M,(\Lambda_{\cR}^{<a}M)^{\Z_p};\F\bigr)
 -\dim_{\Q}H^q_{\TT}\bigl(\Lambda_{\cR}^{<a}M,(\Lambda_{\cR}^{<a}M)^{\Z_p};\Q\bigr)\\
 {}=\sum_{j=q-1}^{q}\dim_{\F}
 \ker\Bigl[H_j\bigl((\Lambda_{\cR}^{<a}M)_{\TT},
 ((\Lambda_{\cR}^{<a}M)^{\Z_p})_{\TT};\Z\bigr)
 \xrightarrow{p}
 H_j\bigl((\Lambda_{\cR}^{<a}M)_{\TT},
 ((\Lambda_{\cR}^{<a}M)^{\Z_p})_{\TT};\Z\bigr)\Bigr].
 \end{gathered}
\]
In high degrees, the $\TT$-equivariant cohomology of
$\Lambda_{\cR}^{<a}M$ relative to its $\Z_p$-fixed point set
vanishes over $\F$. Hence the rational cohomology group and
both kernels vanish in these degrees as well.
The term for $j=-1$ vanishes. For each $j\ge0$, the dimension
of the kernel of multiplication by $p$ in degree $j$ occurs twice
in the alternating sum over $q\ge0$, with sign $(-1)^j$ for $q=j$
and sign $(-1)^{j+1}$ for $q=j+1$. Thus
\[
 \sum_{q\ge0}(-1)^q d_q
 =\sum_{q\ge0}(-1)^q\dim_{\Q}
 H^q_{\TT}\bigl(\Lambda_{\cR}^{<a}M,(\Lambda_{\cR}^{<a}M)^{\Z_p};\Q\bigr).
\]

For $b\in\{a,a/p\}$, only finitely many critical circles lie
below $b$. Consider the usual rotation action on
$(\Lambda_{\cR}^{<b}M,M)$ and filter this pair by regular sublevels
with one critical length between successive levels. Below the first
positive critical length, the relative $\TT$-equivariant cohomology
over $\Q$ vanishes by Section~\ref{sec:barcode-counts} and the
Serre spectral sequence.
By the rational equivariant version of \eqref{local:split} and
Lemma~\ref{lem:local-circle}, each good iterate of index $q$
contributes $(-1)^q$ to the Euler characteristic and each bad
iterate contributes zero. Hence $H^*_{\TT}(\Lambda_{\cR}^{<b}M,M;\Q)$
is finite-dimensional and we have
\[
 \sum_{q\ge0}(-1)^q\dim_{\Q}H^q_{\TT}(\Lambda_{\cR}^{<b}M,M;\Q)
 =\sum_{q\ge0}(-1)^q M_q(b).
\]

Since $p$ is invertible in $\Q$, the equivariant homeomorphism
$\psi_p$ and \cite[Lemma~4.1]{W} give
\[
 H^q_{\TT}\bigl((\Lambda_{\cR}^{<a}M)^{\Z_p},M;\Q\bigr)
 \cong H^q_{\TT}\bigl((\Lambda_{\cR}^{<a/p}M)^{(p)},M;\Q\bigr)
 \cong H^q_{\TT}(\Lambda_{\cR}^{<a/p}M,M;\Q).
\]
By additivity of the Euler characteristic over $\Q$ for
the triple of Borel constructions
$M_{\TT}\subset\bigl((\Lambda_{\cR}^{<a}M)^{\Z_p}\bigr)_{\TT}
\subset(\Lambda_{\cR}^{<a}M)_{\TT}$, we obtain
\begin{equation}\label{sp:trunc}
 \sum_{q\ge0}(-1)^q d_q
 =\sum_{q\ge0}(-1)^q\bigl(M_q(a)-M_q(a/p)\bigr).
\end{equation}

Finally, sum \eqref{sp:alt} over $q\ge0$ with $q\equiv n-1\pmod 2$.
On the left we obtain
\[
 \sum_{q\equiv n-1\pmod 2}(d_q-d_{q-1})
 =(-1)^{n-1}\sum_{q\ge0}(-1)^q d_q.
\]
We use \eqref{sp:trunc} to evaluate the alternating sum and
cancel $M_q(a)-M_q(a/p)$ for $q\equiv n-1\pmod 2$ on both sides.
Reindexing the terms involving $T_{q+1}^-$ gives
\[
 \nu_{\overline{n-1}}(a)
 =\sum_{q\equiv n\pmod 2}\bigl(W_q(a)-W_q(a/p)\bigr)
 =W_{\bar n}(a)-W_{\bar n}(a/p).
\]
When $n$ is even, the term $M_0(a)-M_0(a/p)$ comes from
\eqref{sp:trunc}, and $T_0^-(a)=T_0^-(a/p)=0$.
The inequalities in \eqref{sp:steps} follow from
\eqref{eq:dual} and \eqref{eq:refined}.
Choose $k$ so large that $a/p^k$ lies below the first
positive critical length. Summing \eqref{sp:steps} at
$a,a/p,\ldots,a/p^{k-1}$ and using
$W_{\bar n}(a/p^k)=T_{\overline{n-1}}(a/p^k)=0$ gives $0\le W_{\bar n}(a)\le T_{\overline{n-1}}(a)$.
\end{proof}

\section{Morse rigidity}\label{sec:excess}

Throughout this section, let $M$ and $F$ be as in
Theorem~\ref{main:rig}. Denote the distinct prime closed geodesics
on $(M,F)$ by $c_1,\ldots,c_r$, where $r=\cN(M,F)$.
As noted in Section~\ref{intro:background}, the finiteness of
$\cN(M,F)$ implies \eqref{intro:params}.

\subsection{Finite bars and equality in the Smith inequality}
\label{sec:strong-morse}

Fix a sufficiently large odd prime $p$.
To apply Proposition~\ref{local} in high degrees, we first
locate the endpoints of finite bars and then find intervals
on which equality holds in the Smith inequality.

For $1\le i\le r$, put
\[
 s_i\mathrel{\coloneqq}\frac{\cL(c_i)}{\widehat i(c_i)},\qquad
 \Sset\mathrel{\coloneqq}\{s_i:1\le i\le r\}.
\]
Each ratio $s_i$ is positive by \eqref{eq:positive}.
For each degree $j$ and each $s\in\Sset$, let
$M_j[s]$ count the good iterates $c_i^m$ of index $j$ with $s_i=s$,
so that $M_j=\sum_{s\in\Sset}M_j[s]$.

By \eqref{eq:local-endpoints}, every bar of degree $j$
begins at the length of a good iterate of index $j-1$ or $j$.
If the bar is finite, it ends at the length of a good iterate
of index $j$ or $j+1$. If $s_i=s$ and
$i(c_i^m)\in\{j-1,j,j+1\}$, then by \eqref{eq:strictindex}
the length $\cL(c_i^m)=sm\widehat i(c_i)$ lies in
$I_j[s]\mathrel{\coloneqq}[s(j-n),s(j+n)]$.

Since $\Sset$ is finite, for all sufficiently large $j$ the
intervals $I_j[s]$ for distinct $s$ are separated by more than
$C_{\F}$. By Proposition~\hyperref[it:depth-finite]{\ref*{x:l:depth}\textup{(\ref*{it:depth-finite})}}, both endpoints of each finite
bar of degree $j$ then lie in $I_j[s]$ for a unique $s$.
For such $j$, let $T_j[s]$ count the finite bars of degree $j$
with both endpoints in $I_j[s]$. Thus $T_j=\sum_{s\in\Sset}T_j[s]$.
The counts $M_j[s]$ are independent of $p$. Both $T_j[s]$ and
the lower bound on $j$ in its definition may depend on $p$.

\begin{lemma}\label{lem:smith-interval}
The function $a\mapsto T_{\overline{n-1}}(a)$ is bounded on $(0,\infty)$.
Moreover, there exists a nonempty bounded open interval
$I\subset(0,\infty)$ with $\inf I>0$ such that, for every
$s\in\Sset$ and every integer $k\ge1$,
\begin{equation}\label{eq:interval-equality}
 T_{\overline{n-1}}(a)=T_{\overline{n-1}}(a/p)\qquad
 \text{for every regular value }a\in s p^k I\text{ of }\cR.
\end{equation}
\end{lemma}
\begin{proof}
A finite bar containing $a$ begins in $[a-C_{\F},a)$.
Summing \eqref{eq:local-endpoints} over $q\equiv n-1\pmod 2$,
we see that the number of finite bars of this parity beginning
at a critical length $b$ is at most the number of good iterates
of length $b$. Hence
$T_{\overline{n-1}}(a)\le\sum_{i=1}^r\bigl(1+\lfloor C_{\F}/\cL(c_i)\rfloor\bigr)$.

Following the proof of \cite[Proposition~5.4]{W}, we maximize
$\sum_{s\in\Sset}T_{\overline{n-1}}(sx)$ over all $x>0$ for
which $sx$ is a regular value of $\cR$ for every $s\in\Sset$.
The sum attains its maximum since it is bounded and
integer-valued. The critical lengths form a locally finite set,
so each summand is constant near a maximizer. We may therefore
choose a bounded open interval $I$ with $\inf I>0$ such that,
for each $x\in I$, all the values $sx$ are regular and the
sum is maximal.

Let $k\ge1$ and $x\in p^k I$ with all $sx$ regular. For each
$s\in\Sset$ the values $sx/p^j$ are regular for $0\le j\le k$.
By \eqref{eq:refined}, $T_{\overline{n-1}}(sx)\ge T_{\overline{n-1}}(sx/p)\ge\cdots\ge
T_{\overline{n-1}}(sx/p^k)$. Since the sum at $x/p^k$ is maximal, equality
holds at each step for every $s$. The points $x$ for which $sx$ is regular
for every $s\in\Sset$ are dense in $p^k I$.
For fixed $s\in\Sset$, the functions
$a\mapsto T_{\overline{n-1}}(a)$ and
$a\mapsto T_{\overline{n-1}}(a/p)$ are locally constant near
any regular value $a\in s p^k I$, since $a/p$ is also regular.
It follows by density that \eqref{eq:interval-equality} holds
at every such $a$.
\end{proof}

\subsection{The common index jump theorem and Morse rigidity}\label{sec:forward}

We will prove that $M_{q-1}=M_q-b_q=M_{q+1}$ for every
$q\ge n+1$ with $q\equiv n-1\pmod 2$ by counting the right endpoints
of finite bars of degrees $2N-q$ and $2N+q$.
To choose $2N$ in the middle third of $p^k I$ for every
sufficiently large $k$, we use a version of the enhanced common
index jump theorem of Duan, Long and Wang \cite[Theorem~3.5]{DLW}
in which the integers $N$ can be chosen with bounded gaps.
We also need divisibility conditions to compare the Betti
numbers and apply Proposition~\ref{local}.

Let $\mathbb N\mathrel{\coloneqq}\{1,2,\ldots\}$. We say that a strictly increasing sequence $(N_k)_{k\ge1}$ of positive integers
has \emph{bounded gaps} if ${\sup_{k\ge1}(N_{k+1}-N_k)<\infty}$.

In our notation, \cite[Theorem~3.5]{DLW} or \cite[Theorem~3.3 and Corollary~3.6]{CGG} (see also \cite{DLWZ}) gives the following lemma.

\pdfbookmark[3]{Enhanced common index jump theorem with bounded gaps}{common-index-jump}
\begin{lemma}[Enhanced common index jump theorem with bounded gaps]\label{main:returns}
Let $c_1,\ldots,c_r$ be any finite collection of prime closed geodesics of a bumpy
Finsler metric on $M$ with $\widehat i(c_j)>0$ for every $j$.
For any $\bar m,L\in\mathbb N$ and $\delta>0$, there are infinitely
many $(r+1)$-tuples $(N,m_1,\ldots,m_r)$ of positive multiples
of $L$ such that $2m_j>\bar m$ and
\begin{equation}\label{four:return}
 \begin{gathered}
 i(c_j^{2m_j-m})=2N-i(c_j^m),\\
 2N-(n-1)\le i(c_j^{2m_j})\le 2N+(n-1),\\
 i(c_j^{2m_j+m})=2N+i(c_j^m)
 \end{gathered}
\end{equation}
for $1\le j\le r$ and $1\le m\le\bar m$. Moreover, we may require that
\[
 \big|2m_j\widehat i(c_j)-2N\big|<\delta\qquad(1\le j\le r).
\]
The integers $N$ can be chosen with bounded gaps.
\end{lemma}
\begin{proof}
Since $M$ is orientable, we may choose a periodic orthonormal
frame of the normal bundle of each $c_j$. In this frame, the
transverse linearized geodesic flow along $c_j$ defines a path
$\Phi_j$ in $\mathrm{Sp}(2n-2)$. The Conley--Zehnder index of
$\Phi_j^m$ equals $i(c_j^m)$ for every $m\ge1$
(see \cite[Section~3]{DLW}). Thus $\Phi_j$ has
mean index $\widehat i(c_j)>0$.

Apply \cite[Corollary~3.6]{CGG} to these paths with
$\ell_0=\bar m$ and $\eta=\delta$. We may require the common
index shift and all iteration numbers to be divisible by $2L$.
Writing them as $2N$ and $2m_j$, respectively, we have
$N,m_j\in L\mathbb N$ and $2m_j>\bar m$ for every $j$.
Condition \textup{(IR1)} gives $|2m_j\widehat i(c_j)-2N|<\delta$
and the middle estimate in \eqref{four:return}. Since $F$ is
bumpy, the correction term in \textup{(IR3)} vanishes.
Thus \textup{(IR2)} and \textup{(IR3)} give the two equalities
in \eqref{four:return}. The shifts $2N$ have bounded gaps,
and hence so do the integers $N$.
\end{proof}

\begin{proof}[Proof of Theorem~\ref*{main:rig}]
We make the same choice of $p$ and $N$ for all $q$ in a
fixed finite range, as we shall need in Section~\ref{sec:ratios}.
Fix an integer $Q\ge n+1$ and let
\[
 n+1\le q\le Q,\qquad q\equiv n-1\pmod 2.
\]
Choose $\bar m\in\mathbb N$
so that $\bar m\min_i\widehat i(c_i)>Q+2n+3$. Choose a sufficiently
large prime $p>\bar m$ dividing neither the numerator nor the
denominator of any rational ratio $\cL(c_i)/\cL(c_j)$ in lowest terms.
For this $p$, choose an interval $I$ as in Lemma~\ref{lem:smith-interval}.

Recall from Section~\ref{sec:reference} that $D=d(h+1)-2$
is a period of $(b_j)_{j\ge n}$.
Apply Lemma~\ref{main:returns} to all $r$ distinct prime closed geodesics
with this $\bar m$,
$L=\operatorname{lcm}(D,p)$ and $0<\delta<1$. Since the integers
$N$ can be chosen with bounded gaps, for every sufficiently large
$k$ we can choose $(N,m_1,\ldots,m_r)$ with $2N$ in the middle
third of $p^k I$.

Let $\sigma\in\{-1,1\}$ and $v\in\{0,1\}$. We claim that
\begin{equation}\label{translate}
 M_{2N+\sigma q+v}[s]=M_{q+\sigma v}[s]\qquad(s\in\Sset).
\end{equation}
Indeed, suppose that $i(c_j^\ell)=2N+\sigma q+v$.
Since $q+\sigma v\ge n$, the middle estimate in \eqref{four:return}
excludes $\ell=2m_j$. If $|\ell-2m_j|>\bar m$, then \eqref{eq:strictindex} and
Lemma~\ref{main:returns} give
\begin{align*}
 |i(c_j^\ell)-2N|
 &\ge |\ell-2m_j|\widehat i(c_j)
       -|i(c_j^\ell)-\ell\widehat i(c_j)|
       -|2m_j\widehat i(c_j)-2N|\\
 &>\bar m\widehat i(c_j)-(n-1)-\delta>Q+1,
\end{align*}
which is impossible. Since Morse indices are nonnegative,
\eqref{four:return} now gives $\ell=2m_j+\sigma m$ with
$1\le m\le\bar m$ and
\[
 2N+\sigma q+v=i(c_j^{2m_j+\sigma m})=2N+\sigma i(c_j^m).
\]
Thus $i(c_j^m)=q+\sigma v$. Conversely, if $i(c_j^m)=q+\sigma v$, then
$m\le\bar m$ by \eqref{eq:strictindex}, and \eqref{four:return}
gives $i(c_j^{2m_j+\sigma m})=2N+\sigma q+v$.
Since $c_j^m$ and $c_j^{2m_j+\sigma m}$ have indices of the same
parity, one is good if and only if the other is.
This proves \eqref{translate}.

We next count the right endpoints of finite bars of degree $2N+\sigma q$.
Fix $s\in\Sset$. For large $k$, the interval $I_{2N+\sigma q}[s]$
lies in $s p^k I$, since its endpoints are within $s(Q+n)$ of
$2Ns$ and $2N$ lies in the middle third of $p^k I$.
Consider the good iterates $c_j^\ell$ with $s_j=s$ and
$i(c_j^\ell)\in\{2N+\sigma q,2N+\sigma q+1\}$.
By \eqref{eq:strictindex} and the separation of the intervals
for distinct ratios, these are precisely the good iterates
of either index whose lengths lie in $I_{2N+\sigma q}[s]$.
By \eqref{eq:local-endpoints}, every bar counted by
$T_{2N+\sigma q}[s]$ ends at the length of one of these iterates.

For each such iterate $c_j^\ell$, we claim that
$a=\cL(c_j^\ell)$ is admissible for $p$.
The proof of \eqref{translate} gives $\ell=2m_j+\sigma m$
with $1\le m\le\bar m<p$.
Since $p\mid m_j$, we have $p\nmid\ell$.
If $a=\cL(c_i^{m'})$, then $\ell\cL(c_j)=m'\cL(c_i)$, so
our choice of $p$ gives $p\nmid m'$ as well.

At regular values just below and above $a$,
\eqref{eq:interval-equality} and Proposition~\ref{thm:smith}
give $\nu_{\overline{n-1}}=0$. We may therefore apply
\eqref{bd} in degree $2N+\sigma q$ at $a$.
Summing over the distinct lengths $a$ and using
\eqref{translate} with $v=1$, we obtain
\begin{equation}\label{two}
 T_{2N+\sigma q}[s]=M_{2N+\sigma q+1}[s]=M_{q+\sigma}[s].
\end{equation}

For both signs we have $b_{2N+\sigma q}=b_q$ by
\eqref{eq:both-betti}. Indeed, $D\mid 2N$ and $2N-Q\ge n$ for
large $k$. For odd $n$, divisibility by $n-1$ is preserved under
$q\mapsto 2N\pm q$ since $D=2(n-1)$. For even $n$, negation permutes the residue
classes modulo $D$ for which $b_q=h+1$, since
\[
 -(id-1)\equiv (h+1-i)d-1\pmod D\qquad(1\le i\le h).
\]
Summing \eqref{two} over $s$ and using Proposition~\ref{prop:finite-bars}
and \eqref{translate} with $v=0$, we obtain
\[
 M_{q+\sigma}=T_{2N+\sigma q}
 =M_{2N+\sigma q}-b_{2N+\sigma q}=M_q-b_q.
\]
Since $Q$ was arbitrary, $M_{q-1}=M_q-b_q=M_{q+1}$ for every
$q\ge n+1$ with $q\equiv n-1\pmod 2$.
Taking $q=n+1,n+3,\ldots$ gives \eqref{tail}
since $b_{n+2j}=0$ for all $j\ge0$.
\end{proof}

\subsection{The Morse remainder in degree \texorpdfstring{$n$}{n}}\label{sec:ratios}

The strong Morse inequality in degree $n$ for the critical modules
on the orbit space \cite[Lemma~2.1 and Theorem~2.5, (2.12)]{DLW}
gives
\begin{equation}\label{morse}
 R_n\mathrel{\coloneqq}\sum_{j=0}^n(-1)^{n-j}(M_j-b_j)\ge0.
\end{equation}

For the lower bound of four and Corollary~\ref{cor:one-degree},
the inequality $R_n\ge0$ suffices. For the improved bound in odd
dimensions we need $R_n>0$ when $M_0=0$ and $M_1>0$. To prove
this, we show in Lemma~\ref{max:first} that $R_n$ is the maximum
of $W_{\bar n}(a)$ over the positive regular values $a$ of $\cR$.
Recall from Section~\ref{sec:decomposition} that
\[
 W_{\bar n}(a)=\sum_{q\equiv n-1\pmod 2}
       \bigl(M_{q+1}(a)-T_{q+1}^-(a)\bigr).
\]
Here $T_{q+1}^-(a)$ counts the finite bars of degree $q$
ending strictly below $a$. When $n$ is even, the term with $q=-1$
is $M_0(a)$.

For $q\ge n+1$ with $q\equiv n-1\pmod 2$, we have
$T_q=M_n=M_{q+1}$ by \eqref{main:finite} and \eqref{tail},
since $b_{q+1}=0$. For a given $a$, however, the intervals
$I_q[s]$ for different $s$ may lie on opposite sides of $a$.
To compare $T_{q+1}^-(a)$ with $M_{q+1}(a)$, we shall need
the equality $T_q[s]=M_{q+1}[s]$ for each $s\in\Sset$ and
all sufficiently large $q$ of this parity.
\begin{lemma}\label{sp:slope}
For each $s\in\Sset$ we have
\begin{equation}\label{cs}
 M_j[s]=M_n[s]\qquad(j\ge n,\ j\equiv n\pmod 2).
\end{equation}
Moreover, for every sufficiently large prime $p$, we have
\[
 T_q[s]=M_n[s]\qquad(s\in\Sset,\ q\equiv n-1\pmod 2)
\]
for all sufficiently large $q$, where the threshold may depend on $p$.
\end{lemma}
\begin{proof}
Fix a sufficiently large prime $p$. We first compare
$T_j[s]$ and $T_\ell[s]$ for large $j,\ell\equiv n-1\pmod 2$.
The counts $T_j[s]$ may depend on $p$, whereas $P_j$ does not.
By \eqref{lift:ordinary} and Proposition~\hyperref[it:depth-infinite]{\ref*{x:l:depth}\textup{(\ref*{it:depth-infinite})}}, the
$P_j$ infinite bars of degree $j$ all begin in
$[s_{\F} j-e_{\F},s_{\F} j+e_{\F}]$.
By Section~\ref{sec:strong-morse}, the left endpoint of each such bar lies in some
$I_j[s]$, so $j|s-s_{\F}|\le ns+e_{\F}$. Since $\Sset$ is finite,
this forces $s=s_{\F}$ for all sufficiently large $j$.

If a finite bar of degree $j-1$ ends at $b$, then
\eqref{eq:local-endpoints} gives a good iterate $c_i^m$ of length $b$
and index $j-1$ or $j$. By \eqref{eq:strictindex},
we have $b\in I_{j-1}[s_i]\cap I_j[s_i]$.
For large $j$, the intervals for distinct ratios are disjoint
in each of the two degrees. Hence for each $s\in\Sset$ we have
$b\in I_{j-1}[s]$ if and only if $b\in I_j[s]$.
Thus $T_{j-1}[s]$ counts the finite
bars of degree $j-1$ ending in $I_j[s]$.

As in the derivation of \eqref{rec}, we sum
\eqref{eq:local-endpoints} in degree $j$, this time only over
the critical lengths in $I_j[s]$. For all sufficiently large
$j$ of either parity, we obtain
\begin{equation}\label{iz:eqrank}
 T_j[s]+T_{j-1}[s]
   =M_j[s]+M_{j-1}[s]-\ind_{\{s=s_{\F}\}}P_j.
\end{equation}
For $j\equiv n-1\pmod 2$, subtracting
\eqref{iz:eqrank} in degree $j-1$ from the same identity in degree
$j$ and using \eqref{main:gysin} gives
\[
 T_j[s]-T_{j-2}[s]=M_j[s]-M_{j-2}[s]
       -\ind_{\{s=s_{\F}\}}(b_j-b_{j-2}).
\]
Summing in steps of two, we obtain
\begin{equation}\label{eq:slope-difference}
 T_j[s]-T_\ell[s]=M_j[s]-M_\ell[s]
        -\ind_{\{s=s_{\F}\}}(b_j-b_\ell)
\end{equation}
for all sufficiently large $j,\ell\equiv n-1\pmod 2$.
The last term vanishes whenever $b_j=b_\ell$.

Fix $q\ge n+1$ with $q\equiv n-1\pmod 2$. We now allow $p$
to depend on $q$. Choose $p$ and $N$ as in the proof of
Theorem~\ref{main:rig} with $Q=q$, taking $N$ large enough
for \eqref{eq:slope-difference} to apply to $2N+q$ and $2N-q$.
Since $b_{2N+q}=b_{2N-q}=b_q$, it follows from \eqref{two},
\eqref{eq:slope-difference} and \eqref{translate} with $v=0$ that
\[
 \begin{aligned}
 M_{q+1}[s]-M_{q-1}[s]
 &=T_{2N+q}[s]-T_{2N-q}[s]\\
 &=M_{2N+q}[s]-M_{2N-q}[s]=0.
 \end{aligned}
\]
Taking $q=n+1,n+3,\ldots$ proves \eqref{cs}.

For $q,q'\ge n+1$ with $q\equiv q'\equiv n-1\pmod 2$,
we claim that
\begin{equation}\label{eq:equal-betti}
 b_q=b_{q'}\quad\Longrightarrow\quad
 M_q[s]=M_{q'}[s]\qquad(s\in\Sset).
\end{equation}
Suppose that $b_q=b_{q'}$. Choose $p$ and $N$ as in the
proof of Theorem~\ref{main:rig} with $Q=\max\{q,q'\}$,
taking $N$ large enough for \eqref{eq:slope-difference}
to apply to $2N+q$ and $2N+q'$. By \eqref{two} and \eqref{cs},
\[
 T_{2N+q}[s]=M_n[s]=T_{2N+q'}[s].
\]
Since $b_{2N+q}=b_{2N+q'}$, \eqref{eq:slope-difference} gives
$M_{2N+q}[s]=M_{2N+q'}[s]$. Applying \eqref{translate} with
$v=0$ proves \eqref{eq:equal-betti}. The auxiliary prime may
depend on $q$ and $q'$, but \eqref{eq:equal-betti} is
independent of $p$.

Finally, for any sufficiently large prime $p$, choose $N$
as in the proof of Theorem~\ref{main:rig} with $Q=n+D-1$.
Take $N$ large enough that \eqref{two} holds simultaneously
for $q=n+1,n+3,\ldots,n+D-1$ and each $2N+q$ lies in the
range of \eqref{eq:slope-difference}.
For every sufficiently large $j\equiv n-1\pmod 2$, choose $q$
in this list with $j\equiv q\pmod D$. Since $D\mid 2N$,
\eqref{loop:betti} gives $b_j=b_{2N+q}$. Hence
$M_j[s]=M_{2N+q}[s]$ by \eqref{eq:equal-betti}.
Combining \eqref{eq:slope-difference} with \eqref{two} and
\eqref{cs}, we obtain $T_j[s]=T_{2N+q}[s]=M_n[s]$.
\end{proof}

\begin{lemma}\label{max:first}
For every sufficiently large odd prime $p$ we have
\begin{equation}\label{maxW}
 \max_{a} W_{\bar n}(a)=R_n,
\end{equation}
where $a$ ranges over the positive regular values of $\cR$.
\end{lemma}
\begin{proof}
Put $L_0\mathrel{\coloneqq}(4n+4)\max\Sset$. Take $p$ large enough that
$\frac{2L_0}{p}\sum_i\frac{1}{\cL(c_i)}<1$ and Lemma~\ref{sp:slope} applies.
For this $p$, choose $q_0\ge n$ with $q_0\equiv n-1\pmod 2$
so large that for every $q>q_0$ of this parity the gaps between
the intervals $I_q[s]$ exceed $C_{\F}$ and
$T_q[s]=M_n[s]$ for all $s\in\Sset$.

By Lemmas~\ref{sp:rec} and~\ref{lem:smith-interval},
$0\le W_{\bar n}(a)\le T_{\overline{n-1}}(a)$ and $T_{\overline{n-1}}(a)$ is bounded independently of $a$. Choose a
bounded open interval $I_W$ of regular values away from zero on
which $W_{\bar n}(a)$ is maximal. For every $k\ge1$,
\eqref{sp:steps} shows that $W_{\bar n}$ attains its maximum
at every regular value of $\cR$ in $p^k I_W$.
From $p^k I_W$ remove all points at distance at most $L_0$
from either endpoint or from a point of $\bigcup_i p\cL(c_i)\mathbb N$.
For each $i$, the number of points of $p\cL(c_i)\mathbb N$
within distance $L_0$ of $p^k I_W$ is
$p^k|I_W|/(p\cL(c_i))+O(1)$.
The proportion of the interval removed is at most
$\frac{2L_0}{p}\sum_i\frac{1}{\cL(c_i)}+o(1)$ as $k\to\infty$. By our choice of $p$, the remaining subset
of $p^k I_W$ has positive measure for all sufficiently large $k$.

By \eqref{eq:strictindex} and \eqref{eq:positive}, only finitely
many good iterates have index at most $q_0+1$. Since $I_W$ is
bounded away from zero, we can choose such a $k$ so large that all
these iterates have length less than $\inf(p^k I_W)$.
Only finitely many critical lengths lie in $p^k I_W$,
so we can choose a regular value $a$ in the remaining subset. Thus
\begin{equation}\label{sp:window}
 [a-L_0,a+L_0]\subset p^kI_W,\qquad
 [a-L_0,a+L_0]\cap\bigcup_i p\cL(c_i)\mathbb N=\varnothing .
\end{equation}
By \eqref{sp:window}, every critical length in
$[a-L_0,a+L_0]$ is admissible for $p$. If $a'\in p^k I_W$
is regular, then $a'/p\in p^{k-1}I_W$ is also regular.
Thus $W_{\bar n}$ attains its maximum at both $a'$ and $a'/p$,
so $\nu_{\overline{n-1}}(a')=0$ by \eqref{sp:steps}.
For each critical length $b$ in $[a-L_0,a+L_0]$,
Proposition~\ref{local} applied with regular values just below
and above $b$ gives $\mathfrak t_{q+1}^-(b)=\mathfrak m_{q+1}(b)$
for $q\equiv n-1\pmod 2$.

For $q>q_0$ with $q\equiv n-1\pmod 2$, consider the contributions
of each ratio $s$ to $W_{q+1}(a)=M_{q+1}(a)-T_{q+1}^-(a)$.
If $I_q[s]$ lies below $a$, the two counts for $s$ are
$M_{q+1}[s]$ and $T_q[s]$, both equal to $M_n[s]$ by
Lemma~\ref{sp:slope}. If $I_q[s]$ lies above $a$, both counts
vanish. If $a\in I_q[s]$, then $I_q[s]\subset[a-L_0,a+L_0]$
since $I_q[s]$ has length $2ns<L_0$. Summing
$\mathfrak t_{q+1}^-(b)=\mathfrak m_{q+1}(b)$ over the critical
lengths $b<a$ in $I_q[s]$ shows that the two counts agree
in this case as well. Since each $s\in\Sset$ contributes
zero to the difference, we have $W_{q+1}(a)=0$ for every
$q>q_0$ with $q\equiv n-1\pmod 2$.

For $q\le q_0$, all good iterates of index $q$ or $q+1$ have
length less than $a$. By \eqref{eq:local-endpoints}, every
finite bar of degree $q$ ends strictly below $a$.
Thus $W_{q+1}(a)=M_{q+1}-T_q$. By \eqref{main:finite},
\[
 W_{\bar n}(a)=\sum_{\substack{q\le q_0\\q\equiv n-1\pmod 2}}
           \bigl(M_{q+1}-M_q+b_q\bigr).
\]
For $q\ge n+1$ each summand vanishes by \eqref{tail} since
$b_{q+1}=0$. The sum through $q=n-1$ is exactly $R_n$ by
\eqref{morse}. When $n$ is even the term at $q=-1$ accounts
for $M_0$. This proves \eqref{maxW}.
\end{proof}

\begin{corollary}\label{cor:strict}
If $n$ is odd, $M_0=0$ and $M_1>0$, then $R_n\ge1$.
\end{corollary}
\begin{proof}
Choose a critical length $a$ with $\mathfrak m_1(a)>0$. Let $a_-$ and $a_+$
be positive regular values such that $a_-<a<a_+$ and $(a_-,a_+)$
contains no other critical length. Take an odd prime $p$ large enough for
Proposition~\ref{prop:finite-bars} and Lemma~\ref{max:first}
and such that $a_+/p<\min_i\cL(c_i)$. Then $a$ is admissible for $p$.

Suppose that $R_n=0$. By \eqref{sp:steps} and \eqref{maxW},
we have $\nu_{\overline{n-1}}(a_-)=\nu_{\overline{n-1}}(a_+)=0$.
Since $n$ is odd, we may take $q=0$ in \eqref{bd} and $j=0$
in \eqref{main:finite}. Thus
\[
 0<\mathfrak m_1(a)=\mathfrak t_1^-(a)
 \le T_0=M_0-b_0=0,
\]
a contradiction. Hence $R_n\ge1$ by \eqref{morse}.
\end{proof}

\section{Multiplicity of closed geodesics}\label{sec:four}

We now prove Theorem~\ref{four:main} and
Corollary~\ref{cor:one-degree}.
Since both conclusions are immediate if $\cN(M,F)=\infty$,
we may work under the hypotheses of Theorem~\ref{main:rig}
and retain the notation of Section~\ref{sec:excess}.
In particular, $M$ satisfies \eqref{intro:params},
so $K(M)$ is defined.

\subsection{A counting identity}\label{sec:counting}

By Section~\ref{sec:indices}, either all iterates of a prime closed
geodesic are good or precisely its odd iterates are good. We call
the geodesic non-alternating in the first case and alternating in
the second. Let $r_+$ and $r_-$ denote the numbers of
distinct non-alternating prime closed geodesics $c$ for which $i(c)-n$
is even and odd, respectively.
Recall that $R_n$ denotes the Morse remainder in degree $n$
defined in \eqref{morse}.

\begin{lemma}\label{four:count}
We have
\begin{equation}\label{x:eq:N}
 M_n=K(M)+r_+-r_-+2R_n.
\end{equation}
\end{lemma}
\begin{proof}
Choose $\bar m$ so that $\bar m\min_j\widehat i(c_j)>2n$.
Apply Lemma~\ref{main:returns} with $L=D$ and $0<\delta<1$
to obtain $(N,m_1,\ldots,m_r)$ with $N$ sufficiently large.

We compute the alternating sum of the Morse-type numbers over
$[2N-(n-1),2N+(n-1)]$ in two ways. By \eqref{four:return},
all $c_j^{2m_j}$ have index in this interval.
If $c_j$ is alternating, then $c_j^{2m_j}$ is bad and contributes
nothing. Otherwise $c_j^{2m_j}$ is good and contributes
$(-1)^{n-i(c_j)}$. Thus the total contribution of the iterates
$c_j^{2m_j}$ is $r_+-r_-$.

For $1\le m\le\bar m$ we have
\[
 i(c_j^{2m_j\pm m})=2N\pm i(c_j^m).
\]
In particular, $c_j^{2m_j\pm m}$ is good if and only if $c_j^m$
is good.
By \eqref{eq:strictindex} and Lemma~\ref{main:returns},
\begin{equation}\label{eq:outside-window}
 |i(c_j^\ell)-2N|>\bar m\widehat i(c_j)-(n-1)-\delta>n-1
 \qquad\text{if }|\ell-2m_j|>\bar m.
\end{equation}
Also, $i(c_j^m)\ge n$ for $m>\bar m$ by \eqref{eq:strictindex}.
Hence each good iterate of index less than $n$ contributes twice,
even when its index is zero, since $2m_j-m$ and $2m_j+m$ are
distinct. We obtain
\begin{equation}\label{x:eq:central}
 \sum_{u=1-n}^{n-1}(-1)^{n-u}M_{2N+u}
     =r_+-r_-+2\sum_{j=0}^{n-1}(-1)^{n-j}M_j.
\end{equation}

We next sum the Betti numbers over the same interval.
The first $D$ terms, with $1-n\le u\le d-2$, sum to $K(M)$
by \eqref{eq:K-betti}. For $d-1\le u\le n-1$, we have
$b_{2N+u}=b_u+b_{D-u}$. Indeed, if $u\equiv n\pmod 2$, all
three terms vanish by \eqref{loop:betti}. Otherwise,
since $d-1\le D-u\le n-1$ and $D+2=d(h+1)$,
\eqref{eq:both-betti} gives
\[
 b_u+b_{D-u}
 =\left\lfloor\frac{u+1}{d}\right\rfloor
  +\left\lfloor h+1-\frac{u+1}{d}\right\rfloor
 =\begin{cases}
   h+1,&d\mid(u+1),\\
   h,&d\nmid(u+1).
  \end{cases}
\]
Since $D\mid 2N$ and $0<u<D$, for even $n$ we have
$b_{2N+u}=h+1$ precisely when $u=id-1$ for some $1\le i\le h$,
or equivalently when $d\mid(u+1)$. For odd $n$, we necessarily
have $u=n-1=d-1$, and $(n-1)\mid 2N$ gives $b_{2N+u}=2$.

Since $u\mapsto D-u$ permutes the integers from $d-1$ to
$n-1$ and $b_j=0$ for $0\le j<d-1$, summing gives
\begin{equation}\label{ref:window}
 \sum_{u=1-n}^{n-1} b_{2N+u}=K(M)+2\sum_{j=0}^{n-1}b_j.
\end{equation}

By Theorem~\ref{main:rig} and \eqref{ref:window},
we obtain
\[
 \sum_{u=1-n}^{n-1}(-1)^{n-u}M_{2N+u}
      =-K(M)-2\sum_{j=0}^{n-1}b_j-M_n.
\]
Since $b_j=0$ for $j\equiv n\pmod 2$, \eqref{morse} gives
\[
 \sum_{j=0}^{n-1}(-1)^{n-j}M_j
 =R_n-M_n-\sum_{j=0}^{n-1}b_j.
\]
Combining these two equalities with \eqref{x:eq:central},
we obtain \eqref{x:eq:N}.
\end{proof}

\subsection{At least four distinct prime closed geodesics}\label{sec:basicbounds}

Since $K(M)\ge4$, it suffices to consider the case $r<K(M)$.
We will show that there are at least two distinct prime closed
geodesics of each index parity.

A sequence $(x_j)_{j\ge0}$ is \emph{eventually periodic} if there
is an integer $T\ge1$ such that $x_{j+T}=x_j$ for all
sufficiently large $j$.
We call $T$ an eventual period of the sequence.
For a prime closed geodesic $c$, let $v_j(c)$ be the number of
its good iterates of index $j$. By \eqref{eq:mb},
$M_j=\sum_{i=1}^r v_j(c_i)$.

By Theorem~\ref{main:rig} and \eqref{loop:betti}, the sequence
$(M_j)$ is eventually periodic with even period $D$.
Suppose that only one of $c_1,\ldots,c_r$, say $c$, has Morse
index of a given parity. Since $i(c^m)\equiv i(c)\pmod 2$ for every
good iterate $c^m$, we have $v_j(c)=M_j$ for $j$ of that parity
and $v_j(c)=0$ otherwise. Thus $(v_j(c))$ is also eventually periodic.

\begin{lemma}\label{four:single}
Let $c$ be a prime closed geodesic and suppose that the sequence
$(v_j(c))_{j\ge0}$ is eventually periodic.
Then $i(c^m)=m\widehat i(c)$ for every good iterate $c^m$.
In particular, $\widehat i(c)$ is a positive integer.
\end{lemma}
\begin{proof}
We have $\widehat i(c)>0$ by \eqref{eq:positive}.
Counting the good iterates of $c$ of index at most $k$ and
using \eqref{eq:strictindex}, we obtain
\[
 \lim_{k\to\infty}\frac1k\sum_{j=0}^k v_j(c)
 =
 \begin{cases}
  \dfrac{1}{\widehat i(c)} & \text{if $c$ is non-alternating},\\[6pt]
  \dfrac{1}{2\widehat i(c)} & \text{if $c$ is alternating}.
 \end{cases}
\]
The mean of an eventually periodic sequence of integers is
rational. Hence $\widehat i(c)\in\Q$. If $r_c=0$, the conclusion
follows from \eqref{four:iter}.

Otherwise choose a basis $1,\omega_1,\ldots,\omega_e$ of the
$\Q$-span of $1,\theta_1,\ldots,\theta_{r_c}$ and put
$\omega\mathrel{\coloneqq}(\omega_1,\ldots,\omega_e)$.
Let $T$ be an eventual period of $(v_j(c))$.
Choose a positive even integer $L$ that clears the denominators
of the coordinates of $\theta_1,\ldots,\theta_{r_c}$ in this basis.
Since $\widehat i(c)$ is rational, we may also require
$L\widehat i(c)\in T\Z$. Then
\begin{equation}\label{eq:B_nu}
 L\theta_\ell\equiv B_\ell\cdot\omega\pmod 1,\qquad
 B_\ell\in\Z^e\setminus\{0\},\qquad 1\le\ell\le r_c.
\end{equation}
Each $B_\ell$ is nonzero because $\theta_\ell$ is irrational.
Taking $m=1$ in \eqref{four:iter} gives
$2\sum_{\ell=1}^{r_c}\theta_\ell=\widehat i(c)-i(c)+r_c\in\Q$,
so \eqref{eq:B_nu} and the linear independence of
$1,\omega_1,\ldots,\omega_e$ over $\Q$ imply that
$\sum_{\ell=1}^{r_c} B_\ell=0$.

In what follows, $m$ and $m'$ range over all integers if $c$
is non-alternating and over all odd integers if $c$ is alternating.
The positive integers in this range are precisely the multiplicities
of the good iterates of $c$.
For $z\in\R^e$, define
\[
 J_m(z)\coloneqq m(i(c)-r_c)+r_c+
  2\sum_{\ell=1}^{r_c}\lfloor m\theta_\ell+B_\ell\cdot z\rfloor.
\]
By \eqref{eq:index-iteration}, $J_m(0)=i(c^m)$ for $m>0$.
Since $\sum_{\ell=1}^{r_c}B_\ell=0$, we can also write
\[
 J_m(z)=m\widehat i(c)+\sum_{\ell=1}^{r_c}
 \bigl(1-2\fr{m\theta_\ell+B_\ell\cdot z}\bigr).
\]
Thus $J_m$ is $\Z^e$-periodic. For every integer $k\ge1$,
\eqref{eq:B_nu} gives
$\fr{m\theta_\ell+B_\ell\cdot(k\omega)}=\fr{(Lk+m)\theta_\ell}$.
It follows from \eqref{four:iter} that
\begin{equation}\label{eq:shifted-index}
 J_m(k\omega)=i(c^{Lk+m})-Lk\widehat i(c)
 \qquad\text{whenever }Lk+m>0.
\end{equation}

Fix $j\in\Z$ and put $A_j(z)\mathrel{\coloneqq}\#\{m:J_m(z)=j\}$. Since
$|J_m(z)-m\widehat i(c)|\le r_c$ and $\widehat i(c)>0$, only the
finitely many $m$ with $|m\widehat i(c)-j|\le r_c$ can contribute
to this count. For all sufficiently large $k$, we have $Lk+m>0$
for every such $m$. Since $L$ is even, the translation
$m\mapsto Lk+m$ preserves parity. Thus \eqref{eq:shifted-index} gives
\begin{equation}\label{eq:shifted-count}
 A_j(k\omega)=v_{j+Lk\widehat i(c)}(c).
\end{equation}
Since $L\widehat i(c)$ is a positive multiple of $T$, the
right-hand side of \eqref{eq:shifted-count} is eventually constant.

For each $m$, the function $J_m$ is locally constant outside
the union of hyperplanes
\[
 \Sigma_m\coloneqq
 \{z\in\R^e:m\theta_\ell+B_\ell\cdot z\in\Z
       \text{ for some }1\le\ell\le r_c\}.
\]
In particular, $A_j$ is locally constant outside
$\bigcup_{|m\widehat i(c)-j|\le r_c}\Sigma_m$.
By Kronecker's theorem, the sequence
$(k\omega+\Z^e)_{k\ge k_0}$ is dense in $\R^e/\Z^e$ for each $k_0$.
Since $A_j$ is $\Z^e$-periodic, \eqref{eq:shifted-count}
implies that $A_j$ takes the same value on a dense subset of
$\R^e$. It follows by local constancy that
\begin{equation}\label{eq:count-constancy}
 A_j\text{ is constant on }
 \R^e\setminus\bigcup_{|m\widehat i(c)-j|\le r_c}\Sigma_m.
\end{equation}

We claim that for each $m$, the function $J_m$ is constant on
$\R^e\setminus\Sigma_m$. We first show that $\Sigma_m$ and
$\Sigma_{m'}$ have no hyperplane in common if $m\ne m'$.
Indeed, suppose that the equations
$B_\ell\cdot z=a-m\theta_\ell$ and
$B_{\ell'}\cdot z=a'-m'\theta_{\ell'}$, with $a,a'\in\Z$,
define the same hyperplane. Then $B_{\ell'}=tB_\ell$ for some
$t\in\Q\setminus\{0\}$. By \eqref{eq:B_nu},
$\theta_{\ell'}-t\theta_\ell\in\Q$. Since
$m'\theta_{\ell'}-tm\theta_\ell=a'-ta\in\Q$, we have
$t(m'-m)\theta_\ell\in\Q$. The irrationality of
$\theta_\ell$ implies $m'=m$.

Fix $m$ and a hyperplane in $\Sigma_m$. Consider all
distinct hyperplanes in the sets $\Sigma_{m'}$ with
$|m'-m|\widehat i(c)\le 2r_c$.
This family is locally finite. Let $z_0$ be any point on the
given hyperplane that lies on no other hyperplane in the family.
Choose $z_-$ and $z_+$ on opposite sides, sufficiently close to
$z_0$ that the segment joining them meets no other hyperplane
in the family.

For $j=J_m(z_-)$, we have $|m\widehat i(c)-j|\le r_c$, so
every $m'$ with $|m'\widehat i(c)-j|\le r_c$
satisfies $|m'-m|\widehat i(c)\le 2r_c$.
By construction, both $z_-$ and $z_+$ lie outside
$\Sigma_{m'}$ for every such $m'$. Hence \eqref{eq:count-constancy} gives
$A_j(z_-)=A_j(z_+)$. For every such $m'\ne m$, the segment
avoids $\Sigma_{m'}$, so
$J_{m'}(z_-)=J_{m'}(z_+)$. The contribution of $m$ to the two
counts must therefore be the same. Thus $J_m(z_+)=J_m(z_-)$.

Any two points in $\R^e\setminus\Sigma_m$ can be joined
by a polygonal path that crosses the
hyperplanes of $\Sigma_m$ transversely, each time
at a point lying on no other hyperplane in the above family.
At each crossing the value of $J_m$ is the same on both sides.
This proves the claim.

For each $\ell$, choose a nonzero component of $B_\ell$.
Since this component is an integer, integrating first in the
corresponding coordinate gives
\[
 \int_{[0,1]^e}\fr{m\theta_\ell+B_\ell\cdot z}\,dz=\frac12.
\]
Averaging $J_m$ over the unit cube thus gives $m\widehat i(c)$,
which is its constant value off $\Sigma_m$.
For $m>0$, the irrationality of the $\theta_\ell$ implies that
$0\notin\Sigma_m$. Hence
$i(c^m)=J_m(0)=m\widehat i(c)$ by \eqref{eq:index-iteration}.
Taking $m=1$ gives $\widehat i(c)=i(c)\in\Z_{>0}$
by \eqref{eq:positive}.
\end{proof}

If $c$ is the only one of $c_1,\ldots,c_r$ whose Morse index
has a given parity,
Lemma~\ref{four:single} implies that its good iterates have distinct
indices. Hence $M_j=v_j(c)\le1$ for every $j$ of that parity.

Since $r<K(M)$, \eqref{x:eq:N} and
\eqref{morse} give
\[
 M_n>r-r_-+r_+\ge0.
\]
Thus some prime closed geodesic $c$ has a good iterate of
index $n$. Since $i(c)\equiv n\pmod 2$, $c$ is not counted by
$r_-$. Hence $r-r_-\ge1$ and $M_n\ge2$.
By \eqref{tail}, $M_j=b_j+M_n\ge2$ for every $j\ge n$.
It follows that there are at least two distinct prime closed geodesics
of each index parity. In particular, $\cN(M,F)=r\ge4$.

Since at least two distinct prime closed geodesics have indices congruent
to $n$ modulo two, we also have $r-r_-\ge2$. Thus
\begin{equation}\label{odd:two}
 r<K(M)\quad\Longrightarrow\quad
 r-r_-\ge2,\qquad M_n>r-r_-+r_+.
\end{equation}
\begin{proof}[Proof of Corollary~\ref*{cor:one-degree}]
If $r<K(M)$, then \eqref{tail} and \eqref{odd:two} give
\[
 M_j-b_j=M_n>r-r_-+r_+\ge2\qquad\text{for every }j\ge n.
\]
Thus, if $M_j\le b_j+2$ for some $j\ge n$, then
$\cN(M,F)=r\ge K(M)$.
\end{proof}

\subsection{The improved bound in odd dimensions}\label{sec:central}

Let $n$ be odd and suppose $i(c)>0$ for every prime closed
geodesic $c$. Then $i(c^m)\ge i(c)>0$ for every iterate.
In particular, $M_0=0$.

Since $K(M)=n+1$, it suffices to prove \eqref{odd:bound}
when $r<K(M)$. In this case \eqref{odd:two} holds.
Choose $\bar m$ and $(N,m_1,\ldots,m_r)$ as in the proof of
Lemma~\ref{four:count}. By \eqref{eq:outside-window}, every
iterate $c_j^\ell$ of index $2N$ or $2N+1$ satisfies
$|\ell-2m_j|\le\bar m$. Since all iterates have positive index,
\eqref{four:return} rules out $\ell<2m_j$ and forces
$\ell=2m_j$ when $i(c_j^\ell)=2N$.

If $c_j^{2m_j}$ is good and has index $2N$, then $c_j$ is
non-alternating and $i(c_j)$ is even. Since $n$ is odd,
$c_j$ is counted by $r_-$. We also have $h=1$ and
$D=2(n-1)$. Since $D\mid N$, \eqref{eq:both-betti} gives
$b_{2N}=2$. Thus \eqref{tail} yields
\begin{equation}\label{odd:center}
 r_-\ge M_{2N}=M_n+b_{2N}=M_n+2.
\end{equation}
Substituting \eqref{x:eq:N} into \eqref{odd:center} gives
$2r_-\ge K(M)+2+r_++2R_n$. Adding $2(r-r_-)$ to both sides
and using \eqref{odd:two}, we obtain
\begin{equation}\label{weak}
 2r\ge K(M)+2+r_++2(r-r_-)+2R_n\ge K(M)+6+2R_n.
\end{equation}

By \eqref{tail}, \eqref{loop:betti} and \eqref{odd:two},
we have
\[
 M_{2N+1}=M_n>r_+.
\]
Among $c_1^{2m_1},\ldots,c_r^{2m_r}$, at most $r_+$ are
good iterates of index $2N+1$, since each such iterate comes
from a non-alternating prime closed geodesic of odd index.
Thus some good iterate of index $2N+1$ has the form
$c_j^{2m_j+m}$ with $1\le m\le\bar m$.
By \eqref{four:return}, $i(c_j^m)=1$. Since $2m_j+m$ and $m$
have the same parity, $c_j^m$ is also good.
Hence $M_1>0$.

Since $M_0=0$, Corollary~\ref{cor:strict} gives $R_n\ge1$.
It follows from \eqref{weak} that
\[
 2r\ge K(M)+8=n+9.
\]
This proves \eqref{odd:bound} and
completes the proof of Theorem~\ref{four:main}.\qed

\begingroup
\renewcommand{\addtocontents}[2]{}
\section*{Acknowledgments}

H. Duan was partially supported by NSFC (12631007, 12271268 and 12361141812)
and Natural Science Foundation of Tianjin (25JCZDJC01030). Z. Qi was partially
supported by NSFC (125B200041). D. Xie was partially supported by NSFC (12631007
and 12271268).

\section*{Declaration of AI use}

The authors carried out this work with the assistance of
ChatGPT~6.3 Astra (OpenAI). In particular, it helped to  develop some of the arguments in Sections~\ref{sec:lengthproof}
and~\ref{sec:smith}. The authors also used it to locate relevant
references and correct imprecise wording.
The authors take full responsibility for the content of this paper.
\par\endgroup

\raggedbottom
\end{document}